\documentclass[preprint,12pt]{elsarticle}

\usepackage{amssymb}
\usepackage{amsmath}
\usepackage{amsthm}
\usepackage{mathrsfs}
\usepackage{bm}
\usepackage{color}
\usepackage{esint}
\usepackage{longtable}
\usepackage{makecell}
\usepackage{multirow}
\usepackage{diagbox}
\usepackage{threeparttable}
\usepackage{booktabs}
\usepackage{enumitem}

\numberwithin{equation}{section}
\newtheorem{thm}{Theorem}[section]
\newtheorem{lem}[thm]{Lemma}
\newtheorem*{thmA}{Theorem A}
\newtheorem*{thmB}{Theorem B}

\newtheorem{prop}[thm]{Proposition}
\newtheorem{cor}[thm]{Corollary}

\newtheorem{rem}[thm]{Remark}

\newtheorem{define}{Definition}[section]

\begin{document}
	
	\allowdisplaybreaks 

\begin{frontmatter}



\title{Two-phase free boundary problem for a compressible-incompressible model}


\author{Feng Ji}
\ead{jifeng_math@126.com}
\address{School of Mathematics, Southeast University, Nanjing, 211189, P.~R.~China}

\begin{abstract}
	
This paper studies a two-phase free boundary problem motivated by the steady motion of a compressible-incompressible, inviscid, irrotational fluid governed by the Euler equations in two dimensions. The model leads to a quasilinear-linear variational functional, and the regularity theory for minimizers and their free boundaries is developed. The quasilinear term prevents direct application of the classical ACF monotonicity formula and Weiss monotonicity formula. A dichotomy argument based on the rule of ``flatness implies $C^{1,\gamma}$"--whose proof relies on partial boundary Harnack inequalities and linearization techniques--yields the local Lipschitz regularity of the minimizer without relying on the ACF monotonicity formula. By a planar translation argument, the author proves that every blow-up limit at a two-phase point is a two-plane solution, without assuming one-homogeneity derived from Weiss monotonicity formula or imposing a density condition on the zero phase. This classification supplies the flatness need to obtain $C^{1,\gamma}$ regularity of each phase boundary even at branch points. These results provide a foundation for further study of regular and singular free boundary behavior in compressible-incompressible flows.

\end{abstract}


\end{frontmatter}


\tableofcontents

\section{Introduction} \label{s1}

This paper develops the theory of the two-phase free boundary problem governed by the Euler equations for compressible-incompressible fluids. This model is related to a quasilinear-linear two-phase problem, which to our knowledge has not been addressed in the free boundary literature.

\subsection{Formulation of the physical problem} \label{s1-1}

We begin by formulating the physical problem. The aim of this paper is to study the multi-phase flows involving compressible gas, thereby laying the groundwork for more physical problems.

\subsubsection{The equations of the compressible-incompressible fluid}

\begin{figure}[!h] \centering
	\includegraphics[width=90mm]{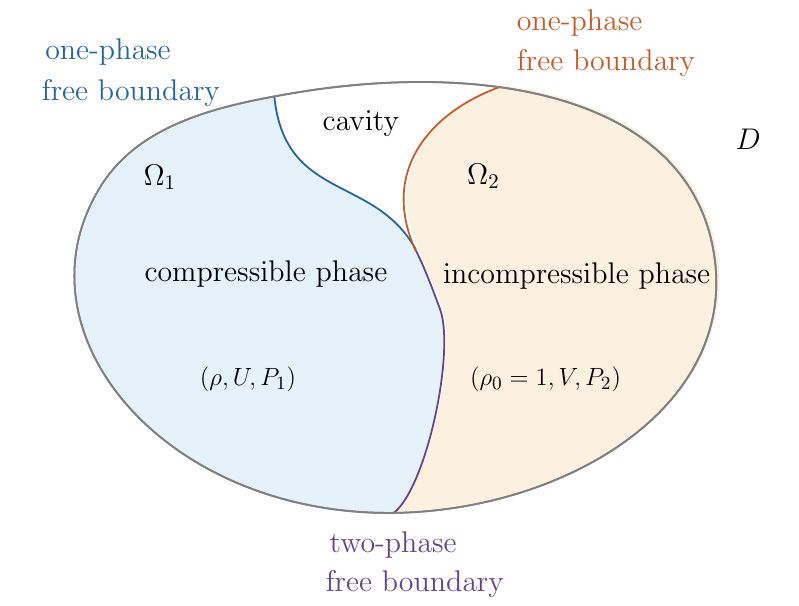}
	\caption{The compressible-incompressible two-phase fluid.}
	\label{fig1}
\end{figure}

Let $D\subset\mathbb{R}^2$ be a two-dimensional domain with coordinates $(x_1,x_2)$, filled with a stationary, inviscid, irrotational two-phase fluid consisting of compressible and incompressible phases, see Figure \ref{fig1}.

We first consider the compressible phase and denote its velocity field by $U=(U_1,U_2)$, its variant density by $\rho$, and its pressure by $P_1$. Assume that the compressible flow occupies the domain $\Omega_1\subset D$. The equations governing $(U,P_1)$ for the steady motion of a compressible, irrotational, inviscid fluid are
\begin{equation} \label{E1}
\begin{cases}
\nabla\cdot (\rho U)=0 & \text{in} \quad \Omega_1, \quad \text{(mass conservation)} \\
(\rho U\cdot\nabla)U + \nabla P_1 =0 & \text{in} \quad \Omega_1, \quad \text{(momentum balance)} \\
\nabla\times U=0 & \text{in} \quad \Omega_1. \quad\, \text{(irrotation)}
\end{cases}
\end{equation}
For definiteness, assume that the compressible flow is adiabatic and isentropic, so that
$$P_1=\frac1\gamma\rho^\gamma$$
for positive constant $\gamma>1$ (for gases, $1<\gamma<2$). Assume that the mass flux across every smooth simple closed curve contained in the phase is zero. This condition follows from mass conservation on any simply connected component. Thus the compressible phase admits the stream function $u$ satisfying
$$\nabla^\perp u = \rho U$$
with $\nabla^\perp=(\partial_{x_2},-\partial_{x_1})$. The irrotational condition of $U$ then gives
\begin{equation} \label{e01}
div\left( \frac{1}{\rho(|\nabla u|^2)}\nabla u \right)=0 \quad \text{in} \quad \Omega_1.
\end{equation}
Since $U$ is irrotational and $P_1=\frac{1}{\gamma}\rho^\gamma$, the momentum equation gives
$$\nabla\left( \frac{|U|^2}{2} + \frac{\rho^{\gamma-1}}{\gamma-1} \right)= 0 \quad \text{in} \quad \Omega_1.$$
Thus the Bernoulli quantity is constant on each connected component of $\Omega_1$. We prescribe the same \emph{Bernoulli constant} $\mathcal{B}_1$ on all components of the compressible phase. Substituting $U=\frac{1}{\rho}\nabla^\perp u$ yields the \emph{Bernoulli's law} for the compressible fluid:
\begin{equation} \label{B1}
\frac12\frac{|\nabla u|^2}{\rho^2} + \frac{\rho^{\gamma-1}}{\gamma-1} = \mathcal{B}_1 \quad \text{in} \quad \Omega_1.
\end{equation}
Let $q:=|U|$ denote the speed of the compressible fluid. Then \eqref{B1} turns to
\begin{equation} \label{B2}
\frac{q^2}{2} + \frac{\rho^{\gamma-1}}{\gamma-1} = \mathcal{B}_1 \quad \text{in} \quad \Omega_1.
\end{equation}
The sound speed of the fluid is defined by $c(\rho)=\sqrt{\rho^{\gamma-1}}$, and the Mach number of the fluid is given by $M=\frac{q}{c(\rho)}$. We say the fluid is \emph{subsonic} when $M<1$, and \emph{supersonic} when $M>1$.

Denote $q_{\rm cr}=\sqrt{\rho_{\rm cr}^{\gamma-1}}$. Substituting $q_{\rm cr}$ into \eqref{B2} yields
$$\rho_{\rm cr}=\left( \frac{2(\gamma-1)\mathcal{B}_1}{\gamma+1} \right)^{\frac{1}{\gamma-1}} \quad \text{and} \quad q_{\rm cr}=\sqrt{\frac{2(\gamma-1)\mathcal{B}_1}{\gamma+1}}.$$
In this way, the compressible fluid is subsonic if and only if $q<q_{\rm cr}$, and we consider only the subsonic case. Furthermore, we regard \eqref{B1} as a function of $s$ and $\rho$:
$$\mathcal{F}(s,\rho)=\frac{s}{2\rho^2}+\frac{\rho^{\gamma-1}}{\gamma-1}-\mathcal{B}_1.$$
Direct computation shows that
$$\frac{\partial\mathcal{F}(s,\rho)}{\partial\rho}=-\frac{s}{\rho^3} + \rho^{\gamma-2}=\rho^{-3}(\rho^{\gamma+1}-s)>0.$$
The last inequality follows from the subsonic assumption. By virtue of the implicit function theorem, we may write $\rho=\rho(s)$, a decreasing function satisfying
$$\frac{d\rho(s)}{ds}=\frac{\rho}{2(s-\rho^{\gamma+1})}<0.$$
Hence, the subsonic fluid satisfies
$$\rho>\rho_{\rm cr}>0.$$
Moreover, setting $q=0$ gives the maximum density $\rho_m:=\left( (\gamma-1)\mathcal{B}_1 \right)^{\frac{1}{\gamma-1}}$. Consequently, equation \eqref{e01} is elliptic in the subsonic regime, and uniformly elliptic in the sense that for any $\xi\in\mathbb{R}^2\backslash\{0\}$, there exist constants $c_1,c_2>0$ such that
$$c_1|\xi|^2\leq a_{ij}(|\nabla u|^2)\xi_i\xi_j\leq c_2|\xi|^2$$
with $a_{ij}(|\nabla u|^2)=H(|\nabla u|^2)\delta_{ij}+2H'(|\nabla u|^2)\partial_i u\partial_j u$, since
$$H(s)+2sH'(s)=\frac{\rho^{\gamma+1}}{\rho(\rho^{\gamma+1}-s)}\in[c_1,c_2]$$
in every compact subinterval of the subsonic density range $(\rho_{\rm cr},\rho_m)$.

Now consider the incompressible fluid occupying the domain $\Omega_2\subset D$ with velocity field $V=(V_1,V_2)$, density $\rho_0\equiv1$ and pressure $P_2$. Then $(V,P_2)$ satisfies
\begin{equation*}
\begin{cases}
\nabla\cdot V=0 & \text{in} \quad \Omega_2, \quad \text{(conservation of mass)}\\
(V\cdot\nabla)V + \nabla P_2 =0 & \text{in} \quad \Omega_2, \quad \text{(balance of momentum)}\\
\nabla\times V=0 & \text{in} \quad \Omega_2. \quad\, \text{(irrotation)}
\end{cases}
\end{equation*}
The same flux condition yields the stream function $v$ satisfying
$$\nabla^\perp v =V$$
and
$$\Delta v=0 \quad \text{in} \quad \Omega_2.$$
The momentum balance indicates the \emph{Bernoulli's law} for the incompressible fluid:
$$\frac12|\nabla v|^2 + P_2 = \mathcal{B}_2 \quad \text{in} \quad \Omega_2$$
with a prescribed common \emph{Bernoulli constant} $\mathcal{B}_2$ on each connected component.

\subsubsection{The free boundary conditions}

On each smooth portion of the free boundary, the kinematic condition gives $U\cdot\bm n=0$ on $\partial\Omega_1$ and $V\cdot\bm n=0$ on $\partial\Omega_2$ with the unit normal $\bm n$. Hence the tangential derivative of the corresponding stream function vanishes there, and the stream functions remain constant along each connected free boundary.

Consider the flow configurations in which the two stream functions $u,v$ take a common constant value on free boundary components. By adding suitable constants, we may thus normalize $u=0$ on $\partial\Omega_1$ and $v=0$ on $\partial\Omega_2$. We further assume that $u>0$ in $\Omega_1$ and $v<0$ in $\Omega_2$. With these choices, define
\begin{equation*}
\psi(x_1,x_2):=
\begin{cases}
u \quad \text{in} \quad \Omega_1, \\
v \quad \text{in} \quad \Omega_2, \\
0 \quad \text{elsewhere.}
\end{cases}
\end{equation*}
Under this configuration, the two fluid domains are $\Omega_1=\{\psi>0\}$, $\Omega_2=\{\psi<0\}$. We define the \emph{one-phase free boundaries}
$$\Gamma_{\rm op}^+:=\partial\{\psi>0\}\backslash\partial\{\psi<0\}, \quad 
\Gamma_{\rm op}^-:=\partial\{\psi<0\}\backslash\partial\{\psi>0\}$$
and the \emph{two-phase free boundary}
$$\Gamma_{\rm tp}:=\partial\{\psi>0\}\cap\partial\{\psi<0\}.$$

A key ingredient in the formulation of this two-phase model is deriving the free boundary conditions. On the one-phase free boundaries $\Gamma_{\rm op}^\pm$, there exists a constant pressure $P_0$ such that
\begin{equation*}
\begin{cases}
P_1=P_0 & \text{on} \quad \Gamma_{\rm op}^+, \\
P_2=P_0 & \text{on} \quad \Gamma_{\rm op}^-,
\end{cases}
\end{equation*}
which yields
\begin{equation*}
\begin{cases}
\frac{|\nabla \psi^+|^2}{2\rho_a^2}+\frac{\rho_a^{\gamma-1}}{\gamma-1} = \mathcal{B}_1 & \text{on} \quad \Gamma_{\rm op}^+, \\[2ex]
\frac{|\nabla\psi^-|^2}{2} + P_0 =\mathcal{B}_2 & \text{on} \quad \Gamma_{\rm op}^-,
\end{cases}
\end{equation*}
where $\psi^+:=\max\{\psi,0\},$ $\psi^-:=-\min\{\psi,0\}$ and $\rho_a=(\gamma P_0)^{1/\gamma}$. We take the prescribed $P_0$ so that $\rho_{\rm cr}<\rho_a<\rho_m$, and assume $B_2>P_0$. Define positive constants $\lambda_\pm$ by
\begin{equation} \label{l0}
\lambda_+^2:=2(\gamma P_0)^{2/\gamma}\left( \mathcal{B}_1-\frac{(\gamma P_0)^{\frac{\gamma-1}{\gamma}}}{\gamma-1} \right) \quad \text{and} \quad \lambda_-^2:=2(\mathcal{B}_2-P_0),
\end{equation}
so that
$$|\nabla\psi^\pm|^2 = \lambda_\pm^2 \quad \text{on} \quad \Gamma_{\rm op}^\pm.$$

Next, we derive the two-phase free boundary condition on $\Gamma_{\rm tp}$ using the assumption that the pressure is continuous across $\Gamma_{\rm tp}$. That is,
$$P_1=P_2 \quad \text{on} \quad \Gamma_{\rm tp}.$$
Since the problem possesses the variational structure (see Section 1.2), we write the two-phase free boundary condition accordingly in variational form for later convenience. Define
$$F(s)=\int_0^s \frac{1}{\rho(t)}dt,$$
where $\rho(s)$ is determined by Bernoulli's law \eqref{B1} for $0\leq s<s_{\rm cr}:=\rho_{\rm cr}^{\gamma+1}$, and
$$G(s)=\frac{2s}{\rho(s)}-F(s).$$
A direct computation gives
$$\frac{d G(s)}{ds}=\frac{1}{\rho(s)}-\frac{2s}{\rho^2(s)}\frac{d\rho(s)}{ds}>0$$
since $\frac{d\rho(s)}{ds}<0$. Viewing $F$ as a function of $\rho$, we obtain
\begin{align*}
F(\rho) &= \int_{\rho_m}^\rho \frac{1}{\rho}\frac{ds}{d\rho}d\rho \\
&=2 \int_{\rho_m}^\rho \left( 2\mathcal{B}_1-\frac{\gamma+1}{\gamma-1}\rho^{\gamma-1} \right)d\rho \\
&=2\left[ 2\mathcal{B}_1(\rho-\rho_m) - \frac{\gamma+1}{\gamma(\gamma-1)}\left( \rho^\gamma-\rho_m^\gamma \right) \right].
\end{align*}
We further calculate that explicit expression of $G(\rho)$:
\begin{align*}
G(\rho) &= 4\rho\left( \mathcal{B}_1 - \frac{\rho^{\gamma-1}}{\gamma-1} \right) - 2\left[ 2\mathcal{B}_1(\rho-\rho_m) - \frac{\gamma+1}{\gamma(\gamma-1)}\left( \rho^\gamma-\rho_m^\gamma \right) \right] \\
&=4\rho_m\mathcal{B}_1 - \frac{4\rho^\gamma}{\gamma-1} + \frac{2(\gamma+1)}{\gamma(\gamma-1)}\left( \rho^\gamma-\rho_m^\gamma \right) \\
&=\left( -\frac{4}{\gamma-1}+\frac{2(\gamma+1)}{\gamma(\gamma-1)} \right)\left( \rho^\gamma-\rho_m^\gamma \right) \\
&=\frac{2}{\gamma}\left( \rho_m^\gamma-\rho^\gamma \right).
\end{align*}
The third equality follows from
$$\frac{\rho_m^{\gamma-1}}{\gamma-1}=\mathcal{B}_1.$$

We now claim that
$$G(|\nabla\psi^+|^2) - |\nabla\psi^-|^2 = G(\lambda_+^2)-\lambda_-^2 \quad \text{on} \quad \Gamma_{\rm tp}.$$
Indeed, the continuity assumption that $P_1=P_2$ on $\Gamma_{\rm tp}$ implies that
$$|\nabla\psi^-|^2=2(\mathcal{B}_2-P_2)=2\left(\mathcal{B}_2-\frac{1}{\gamma}\rho^\gamma\right) \quad \text{on} \quad \Gamma_{\rm tp},$$
and hence
\begin{align*}
G(|\nabla\psi^+|^2) - |\nabla\psi^-|^2 &= \frac{2}{\gamma}\left( \rho_m^{\gamma} - \rho^\gamma \right) - 2\left( \mathcal{B}_2-\frac{1}{\gamma}\rho^\gamma \right) \\
&=\frac{2}{\gamma}\left( \rho_m^\gamma - \rho_a^\gamma \right) - \lambda_-^2 \\
&=G(\lambda_+^2)-\lambda_-^2 \quad \text{on} \quad \Gamma_{\rm tp},
\end{align*}
where we have used the fact that $\lambda_-^2=2\left( \mathcal{B}_2 - \frac{1}{\gamma}\rho_a^\gamma \right)$.

Consequently, the stream function satisfies the governing equations
\begin{equation} \label{fbp1}
\begin{cases}
div\left( \frac{1}{\rho(|\nabla\psi^+|^2)}\nabla\psi^+ \right) = 0 & \text{in} \quad \{\psi>0\}, \\
\Delta\psi^- = 0 & \text{in} \quad \{\psi<0\},
\end{cases}
\end{equation}
and the free boundary conditions
\begin{equation} \label{fbp2}
\begin{cases}
G(|\nabla\psi^+|^2) - |\nabla\psi^-|^2 = G(\lambda_+^2)-\lambda_-^2 & \text{on} \quad \Gamma_{\rm tp}, \\
|\nabla\psi^\pm| = \lambda_\pm & \text{on} \quad \Gamma_{\rm op}^\pm.
\end{cases}
\end{equation}

\subsection{Energy functional}

The variational theory of two-phase Bernoulli problems originates in the work of Alt, Caffarelli and Friedman \cite{ACF84}. A standard form of the energy is
$$\mathcal{J}_{\rm acf}(u,D)=\int_D \left( |\nabla u|^2 +\lambda_1^2\chi_{\{u>0\}} +\lambda_2^2\chi_{\{u<0\}} +\lambda_0^2\chi_{\{u=0\}} \right) dx,$$
where $\chi_S$ denotes the characteristic function of a set $S$, $dx=dx_1...dx_n$ in $\mathbb{R}^n$, and $\lambda_1,\lambda_2\geq\lambda_0\geq0$. In the classical regime $\lambda_0=\min\{\lambda_1,\lambda_2\}$, and the two phases share a common interface. When $\lambda_1,\lambda_2>\lambda_0$, however, a zero phase of positive measure may separate them. Subtracting the constant $\lambda_0^2\chi_D$ yields the equivalent functional
$$J_{\rm tp}(u,D)=\int_D \left( |\nabla u|^2 +\lambda_+^2\chi_{\{u>0\}} +\lambda_-^2\chi_{\{u<0\}} \right) dx$$
with $\lambda_+^2=\lambda_1^2-\lambda_0^2, \lambda_-^2=\lambda_2^2-\lambda_0^2$. Thus $J_{\rm tp}$ with strictly positive phase weights describes the regime in which cavities and branch configurations are allowed; this distinction is central to the analysis in \cite{DPSV21}.

\begin{figure}[!h] \centering
	\includegraphics[width=90mm]{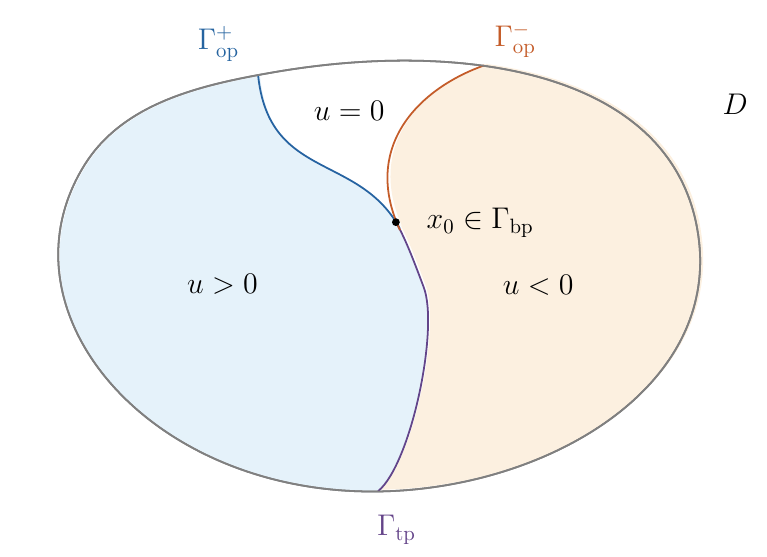}
	\caption{Classification of free boundary points.}
	\label{fig2}
\end{figure}

Following \cite{DPSV21}, in addition to the two-phase free boundary $\Gamma_{\rm tp}$ and the one-phase free boundaries $\Gamma_{\rm op}^\pm$, we further define the \emph{branch point}
$$\Gamma_{\rm bp}:=\left\{ x\in\Gamma_{\rm tp} \ \Big| \ |B_r(x)\cap\{u=0\}|>0 \quad \text{for any $r>0$} \right\},$$
and we call the remaining part $\Gamma_{\rm tp}\backslash\Gamma_{\rm bp}$ the \emph{interior two-phase points}; see Figure \ref{fig2}.
The presence of a zero phase of positive measure allows the free boundary to change from one-phase to two-phase at branch points, introducing an additional difficulty in the regularity analysis; see \cite{DPSV21}.

The first step in the regularity theory is to control the growth of the minimizer near its free boundary. For this purpose, Alt, Caffarelli and Friedman introduced the ACF monotonicity formula in \cite{ACF84}. If $u_1,u_2\in C(B_1)\cap W_{loc}^{1,2}(B_1)$ satisfy
$$u_i\geq0,\qquad \Delta u_i\geq0,\qquad u_1u_2=0
\quad\text{in} \quad B_1,$$
then the quantity
$$\varphi(r;u_1,u_2)=\frac{1}{r^4}\int_{B_r}\frac{|\nabla u_1|^2}{|x|^{n-2}}dx\int_{B_r}\frac{|\nabla u_2|^2}{|x|^{n-2}}dx$$
is non-decreasing in $r$. For minimizers of the two-phase functional, the formula applies to $u^+$ and $u^-$. In particular, $\varphi(0+)$ exists and is bounded by $\varphi(1)$. This gives control of the product of the growth rates of the two phases and, together with the non-degeneracy property, yields Lipschitz continuity across the free boundary.

Several extensions retain the estimates needed for this argument under weaker assumptions. Caffarelli, Jerison and Kenig \cite{CJK02} replaced subharmonicity by the condition $\Delta u_i\geq-1$ and obtained a uniform bound for $\varphi(r)$ at small scales. Matevosyan and Petrosyan \cite{MP11} extended such estimates to uniformly elliptic operators with variable coefficients under suitable continuity assumptions. For nonlinear operators, Dipierro and Karakhanyan \cite{DK18} proved a discrete monotonicity result at non-flat free boundary points in dimension two, for the $p$-Laplace problem with $p$ sufficiently close to $2$.

Once the linear growth of $u$ is established, blow-up analysis becomes a principal tool for studying the regularity of the free boundary. For the classical one-phase Bernoulli functional in dimension two, Weiss's monotonicity formula \cite{W99} concerns the energy
$$W(r)=r^{-2}\int_{B_r} \left(|\nabla u|^2 + \lambda^2\chi_{\{u>0\}}\right)dx - r^{-3}\int_{\partial B_r} u^2 d\mathcal{S},$$
which satisfies, for almost every $r$,
$$\frac{d}{dr}W(r)=2r^{-2}\int_{\partial B_r} \left( \nabla u\cdot\nu - \frac{u}{r} \right)^2  d\mathcal{S}\geq0.$$
For two-phase functional $\mathcal{J}_{\rm tp}$, the corresponding formula holds with $\lambda^2\chi_{\{u>0\}}$ replaced by $\lambda_+^2\chi_{\{u>0\}}+\lambda_-^2\chi_{\{u<0\}}$. The formula implies one-homogeneity of the blow-up limit, and determining its explicit form as half-plane or two-plane solutions requires a further classification argument. In the planar two-phase problem, Spolaor and Velichkov \cite{SV19} combined the Weiss energy with an epiperimetric inequality to obtain regularity also at branch points.

A different approach to the free boundary of regularity is based on linearization and improvement of flatness, namely, the rule of ``flatness implies $C^{1,\gamma}$". In the one-phase setting, De Silva \cite{DS11} introduced a partial boundary Harnack inequality and compactness argument for problems with variable coefficients and a nonzero right-hand side. The normalized deviations from a half-plane solution converge to a solution of a limiting problem, whose regularity yields a better planar approximation at a smaller scale. This approach was developed for two-phase Bernoulli problem \cite{DSFS14} without branch points. De Philippis, Spolaor and Velichkov \cite{DPSV21} completed the argument for branch points and established regularity results in arbitrary dimensions. Their argument treats both the transmission limit and the two-membrane limit arising in the branch regime. In particular, partial boundary Harnack inequalities provide the compactness needed to pass from the original free boundary problem to the limiting system.

For nonlinear energy functionals, the classical monotonicity formulas are generally unavailable in their original form. Quasilinear one-phase energies were studied by Alt, Caffarelli and Friedman \cite{ACF84-2}. In the two-phase setting, Bayrami and Fotouhi \cite{BF24} established the rule of ``flatness implies $C^{1,\gamma}$" for the $p$-Laplace problem and used the resulting regularity estimates in a dichotomy argument to prove Lipschitz continuity of minimizers. This approach is particularly relevant when Lipschitz regularity of $u$ cannot be assumed before the free boundary analysis.

We now introduce the energy associated with the compressible-incompressible model derived in Section \ref{s1-1}. Set
$$H(s)=\frac{1}{\rho(s)},\qquad F(s)=\int_0^s H(t)\,dt,\qquad G(s)=2sH(s)-F(s).$$
We consider $H\in C_{loc}^{1,1}([0,\infty))$ satisfying\footnote{Structural conditions of this type are commonly imposed in the study of quasilinear free boundary problems; see \cite{ACF84-2} for the first two conditions on $H, H'$ and see \cite{DSS19}, (3.6) for the last condition on $H''$. In the present argument, they ensure the uniform ellipticity for the original operator and the rescaled operators in linearization.}
\begin{equation} \label{cond}
\begin{cases}
0<H_m\leq H(s)\leq H_M & \text{for $s>0$}, \\
0\leq H'(s)\leq\frac{H_M}{1+s} & \text{for $s>0$}, \\
|H''(s)|\leq\frac{H_M}{(1+s)^2} & \text{for a.e. $s>0$},
\end{cases}
\end{equation}
where $H_m,H_M$ are positive constants. Notice that the upper bound on $H'$ can be deduced by the bound on $H''$. Consequently,
$$H_m s\le F(s)\le H_M s, \qquad G'(s)=H(s)+2sH'(s)>0.$$
For the constants $\lambda_\pm>0$ determined by the Bernoulli conditions \eqref{l0}, define
$$\mathcal{J}(u,D)=\int_D \left( F(|\nabla u^+|^2)+|\nabla u^-|^2+G(\lambda_+^2)\chi_{\{u>0\}}+\lambda_-^2\chi_{\{u<0\}}\right)dx,$$
where $u^\pm=\max\{\pm u,0\}$ and $dx=dx_1dx_2$.

\begin{define}
	A function $u\in W^{1,2}(D)$ is a minimizer of $\mathcal{J}(u,D)$ in $D$, if for every competitor $v\in W^{1,2}(D)$ satisfying $v=u$ on $\partial D$,
	$$\mathcal{J}(u,D) \leq \mathcal{J}(v,D).$$
	A function $u\in W_{loc}^{1,2}(\mathbb{R}^2)$ is a global minimizer of $\mathcal{J}(u,\mathbb{R}^2)$, if for every ball $B\Subset\mathbb{R}^2$ and every competitor $v\in W^{1,2}(B)$ satisfying $v=u$ on $\partial B$,
	$$\mathcal{J}(u,B) \leq \mathcal{J}(v,B).$$
\end{define}
For notational convenience let's simply write $\mathcal{J}(u)$ when there is no risk of confusion. As in $\mathcal{J}_{\rm tp}$, the zero phase $\{u=0\}$ carries no volume cost, so the formulation allows cavities. Direct calculations of variation (see Section \ref{s2} for details) shows that the minimizer $u$ of $\mathcal{J}(u)$ in $D$ solves the free boundary problem
\begin{equation} \label{fbp0}
\begin{cases}
div\left( H(|\nabla u^+|^2)\nabla u^+ \right) = 0 & \text{in} \quad D\cap\{u>0\}, \\
\Delta u^- = 0 & \text{in} \quad D\cap\{u<0\}, \\
G(|\nabla u^+|^2) - |\nabla u^-|^2 = G(\lambda_+^2)-\lambda_-^2 & \text{on} \quad D\cap\Gamma_{\rm tp}, \\
|\nabla u^\pm| = \lambda_\pm & \text{on} \quad D\cap\Gamma_{\rm op}^\pm.
\end{cases}
\end{equation}
This coincides with the physical problem of compressible-incompressible fluid \eqref{fbp1}-\eqref{fbp2} under further assumptions of \eqref{cond}, after a suitable extension of $\rho$ in the uniform subsonic regime.

\begin{rem}
	The bound on $H''$ in \eqref{cond} may be replaced by the assumption $\lim_{s\to\infty} sH'(s)=0$, with $H\in C([0,\infty))\cap C^1((0,\infty))$ satisfying the first two bounds in \eqref{cond}. For each fixed $H$, the rescaled coefficients in Section \ref{s3} are equicontinuous on compact annuli away from the origin. Under this weaker assumption, the constants in the flatness estimates in Section \ref{s5} may also depends on this modulus of continuity.
\end{rem}

For the functional considered here, the positive phase has the quasilinear term $F(|\nabla u^+|^2)$, whereas the negative phase retains the Dirichlet energy. Consequently, neither the classical ACF formula nor the quadratic Weiss formula applies directly. We develop the flatness estimates through partial boundary Harnack inequalities and linearization, and use them in the subsequent analysis of minimizers and their free boundaries.

\subsection{Main results and innovations} \label{s1-3}

There are two features of the regularity theory for the planar compressible-incompressible problem.

\noindent\textbf{Lipschitz regularity without the classical ACF formula.}
In the classical linear two-phase problem, the ACF-monotonicity formula controls the joint growth of the two phases, whereas the quasilinear equation in the compressible phase prevents its direct application here. We adapt the strategy in \cite{DSS19,BF24} and establish the rule of ``flatness implies $C^{1,\gamma}$" for the mixed equations and use it in a growth dichotomy to prove local Lipschitz continuity of minimizers.

\noindent\textbf{Two-plane blow-ups without an a priori homogeneity theorem.}
For the classical quadratic energy, Weiss monotonicity gives one-homogeneity of blow-up limits. Here the nonlinear density introduces a remainder whose integrability does not follow from Lipschitz control. We use the planar translation comparison of Savin and Valdinoci \cite{SV13} to show that each phase component of a blow-up is a half-plane on which the limit is affine. Nondegeneracy preserves both phases at every two-phase point, so the limit is a two-plane solution and hence one-homogeneous. Improvement of flatness now gives local $C^{1,\gamma}$ regularity of each phase boundary, including at branch points.

The following is the first main result.

\begin{thmA} \label{thmA}
	Let $u$ be a minimizer of $\mathcal{J}(u)$ in $D$. Then the following properties hold.
	\begin{enumerate}[label=(\roman*)]
		\item $u$ satisfies the non-degeneracy property. That is, for any $B_r(x_0)\subset D$ and any $0<\kappa<1$, there exists a constant $C=C(\lambda_\pm,\kappa,H_m,H_M)$ such that if
		$$\frac1r\left( \fint_{B_r(x_0)} \left( u^\pm \right)^2 dx \right)^{1/2} \leq C,$$
		then $u^\pm\equiv0$ in $B_{\kappa r}(x_0)$.
		\item $u$ is locally a Lipschitz function in $D$, namely, $u\in C_{loc}^{0,1}(D)$.
	\end{enumerate}
\end{thmA}

This paper also investigates the regularity of the free boundary by means of the blow-up analysis, utilizing a variational approach introduced in \cite{SV13} instead of Weiss monotonicity formula. I will briefly demonstrate that why the Weiss-type monotonicity formula cannot provide the required monotonicity.

To handle the term $F(|\nabla u^+|^2)$, we construct
\begin{align*}
W_{\rm q}(r) &= r^{-2}\mathcal{J}(u,B_r) - r^{-3}\int_{\partial B_r}\left( H(0)(u^+)^2 + (u^-)^2 \right)d\mathcal{S}
\end{align*}
and calculate that $W_{\rm q}(r)$ satisfies
\begin{align*}
&\quad W_{\rm q}'(r) - R_{\rm q}(t) \\
&=2r^{-2}\int_{\partial B_r} \left[ H(|\nabla u^+|^2)\left( \nabla u^+\cdot\nu - \frac{u^+}{r} \right)^2 + \left( \nabla u^-\cdot\nu - \frac{u^-}{r} \right)^2 \right] d\mathcal{S} \\
&\geq0
\end{align*}
with a remainder term
\begin{align*}
R_{\rm q}(r) &= 2r^{-3}\int_{\partial B_r} (H(|\nabla u^+|^2)-H(0)) u^+\nabla u^+\cdot\nu d\mathcal{S} \\
&\quad + 2r^{-4}\int_{\partial B_r} (H(0)-H(|\nabla u^+|^2))(u^+)^2 d\mathcal{S},
\end{align*}
which is expected to be integrable. However, in the present paper $u$ has only Lipschitz regularity, which is insufficient\footnote{Compared with the work on one-phase compressible water wave \cite{DY24}, a new Weiss-type monotonicity formula works for their $\frac32$-homogeneous blow-up limits, since the assumption of linear decay of $|\nabla u|\to0$ near stagnation points is what exactly makes the remainder term integrable.} to control the $L^1$-norm of $R_{\rm q}(r)$. Consequently, the Weiss energy cannot be used here to verify the homogeneity of blow-up limits.

Recently in 2025, Karakhanyan \cite{K25} introduced a ghost function for quasilinear problems, which gives a criterion to its Weiss-type monotonicity formula but is difficult to verify. In 2026, De Rosa, Neumayer and Yu \cite{DRNY26} used curvature estimates in dimension two to verify the free boundary regularity without relying on a Weiss-type monotonicity formula. These investigation are focused on one-phase configuration.

The two-plane classification and the rule of ``flatness implies $C^{1,\gamma}$" yield the following regularity result.

\begin{thmB}[Regularity of the free boundary] \label{thmB}
	Let $u$ be a minimizer of $\mathcal{J}(u)$ in $D$. Then for every point $x_0\in\Gamma_{\rm tp}$, there exists $r_0>0$ and $0<\gamma<1$ such that the free boundaries $\partial\{u>0\}\cap B_{r_0}(x_0)$ and $\partial\{u<0\}\cap B_{r_0}(x_0)$ are $C^{1,\gamma}$ respectively.
\end{thmB}

A recent work \cite{CHW26} considers the same quasilinear energy density $F(s)\in C^{2,1}$ in both phases in arbitrary dimension. Its flatness theorem includes flat branch points, and the classification result gives regularity at two-phase points where the zero phase has vanishing lower density. For the planar quasilinear-linear energy studied here, a translation argument yields a two-plane blow-up at every two-phase point. This gives regularity of each phase boundary also at branch points, without a density assumption on the zero phase.

Combined with the previous one-phase regularity theory \cite{ACF84-2} for quasilinear problems and \cite{AC81,V23} for linear problems, Theorem B implies the following result.

\begin{cor}[Regularity of the whole free boundary] \label{cor1}
	Let $u$ be a minimizer of $\mathcal{J}(u)$ in $D$. Then the free boundaries $\partial\{u>0\}\cap D$ and $\partial\{u<0\}\cap D$ are locally $C^{1,\gamma}$.
\end{cor}

The regularity results above are motivated by the study of compressible–incompressible two-phase flows. From the physical point of view, this model provides a more accurate description of phenomena such as water in air than a single-phase model, since it captures the interaction between compressible and incompressible phases. Building on the regularity theory developed in this paper, one can further investigate singular behavior of the free boundary. A natural concrete problem in this direction is the Stokes conjecture, which we aim to extend from its verification \cite{VW11} in the one-phase Bernoulli setting to the two-phase case.
	
Mathematically, the problem involves a quasilinear-linear energy functional, together with a mixed elliptic operator and nonlinear boundary conditions. Consequently, the ACF monotonicity formula, proposed in \cite{ACF84} for linear operators, no longer applies; instead, one must rely on techniques developed for nonlinear operators \cite{DSS19}. In addition, the mixed operator lacks continuity properties, which makes calculations near the free boundary delicate and requiring more careful treatment.

The rest of this paper is organized as follows. In Section \ref{s2}, we discuss some preliminary results for the minimizer concerning the governing equations and free boundary conditions, H\"older continuity and non-degeneracy. In Section \ref{s3}, we complete the proof of Theorem A by deriving the Lipschitz regularity of the minimizer applying the rule of ``flatness implies $C^{1,\gamma}$"; the proof of this rule is deferred to Section \ref{s5} for this quasilinear-linear two-phase problem via a linearized technique \cite{DPSV21,DS11,DSFS14}. Section \ref{s4} is devoted to the regularity analysis of the free boundary through the classification of blow-up limits, thereby completing the proof of Theorem B.

\section{Preliminaries} \label{s2}
In this section, we present some basic properties about the minimizer $u$ of $\mathcal{J}(u)$ in $D$. 

\subsection{Basic properties of the minimizer}

Our first property concerns the H\"older continuity of $u$.

\begin{lem} \label{holder}
	Suppose that $u$ is a minimizer of $\mathcal{J}(u)$ in $D$. Then $u\in C_{loc}^{0,\gamma}(D)$ for some $\gamma\in(0,1)$.
\end{lem}

\begin{proof}
	For any competitor $v$ satisfying $v-u\in W_0^{1,2}(B_r(y))$,  the minimality of $u$ and the boundedness of $H$ give
	\begin{equation} \label{e13}
	\begin{aligned}
	\int_{B_r(y)}|\nabla u|^2dx &\leq \max\left\{1,\frac{1}{H_m}\right\}\int_{B_r(y)}\left( F(|\nabla u^+|^2) + |\nabla u^-|^2\right)dx \\
	&\leq C(H_M,H_m)\int_{B_r(y)} |\nabla v|^2 dx + C(\lambda_\pm)r^2.
	\end{aligned}
	\end{equation}
	Fix $B_r(y)\Subset D$ and denote $A_r:=B_r(y)\backslash\overline{B_{r/2}(y)}$ and $c_r:=\fint_{A_r}u dx$. Choose the radial function $0\leq\eta\leq1$ satisfies
	$$\eta=0 \quad \text{in} \quad B_{r/2}(y), \qquad \eta=1 \quad \text{in} \quad \mathbb{R}^2\backslash B_r(y), \qquad |\nabla\eta|\leq\frac{2}{r}.$$
	Then $v:=c_r + \eta(u-c_r)$ is a competitor satisfying
	$$\int_{B_r(y)}|\nabla v|^2 dx \leq 2\int_{A_r}|\nabla u|^2 dx + \frac{8}{r^2}\int_{A_r}|u-c_r|^2 dx.$$
	The Poincar\'e inequality indicates that there exists a universal $C>0$ such that
	$$\int_{B_r(y)}|\nabla v|^2 dx \leq C\int_{A_r}|\nabla u|^2 dx.$$
	Plugging this into \eqref{e13}, we have
	$$\int_{B_r(y)}|\nabla u|^2 dx \leq C_1\int_{A_r}|\nabla u|^2 dx + C_2r^2,$$
	which implies that
	$$\int_{B_{r/2}(y)}|\nabla u|^2 dx \leq \theta_1\int_{B_r(y)}|\nabla u|^2 dx + \theta_2r^2$$
	for $\theta_1=\theta_1(H_m,H_M)\in(0,1)$ and $\theta_2=\theta_2(H_m,H_M,\lambda_\pm)$. By a standard iteration argument, we can deduce that for any $0<r\leq s$,
	$$\int_{B_r(y)}|\nabla u|^2 dx \leq c_1\left( \frac{r}{s} \right)^\eta\left( \int_{B_s(y)}|\nabla u|^2 dx + c_2 s^2 \right).$$
	for some $\eta\in(0,1)$. This yields that $u\in C_{loc}^{0,\gamma}(D)$ for some $\gamma\in(0,1)$; see \cite{GG84}.
\end{proof}

The following Proposition verifies the governing equations and the free boundary conditions for $u$.

\begin{prop} \label{prop1}
	Suppose that $u$ is a minimizer of $\mathcal{J}(u)$ in  $ D$. Then $u$ satisfies
	\begin{equation*}
	\begin{cases}
	div\left( \frac{1}{\rho(|\nabla u^+|^2)}\nabla u^+ \right) = 0 & \text{in} \quad D\cap\{u>0\}, \\
	\Delta u^- = 0 & \text{in} \quad D\cap\{u<0\}.
	\end{cases}
	\end{equation*}
	Moreover, the free boundary conditions
	\begin{equation*}
	\begin{cases}
	G(|\nabla u^+|^2) - |\nabla u^-|^2 = G(\lambda_+^2)-\lambda_-^2 & \text{on} \quad D\cap\Gamma_{\rm tp}, \\
	|\nabla u^\pm| = \lambda_\pm & \text{on} \quad D\cap\Gamma_{\rm op}^\pm
	\end{cases}
	\end{equation*}
	hold in the following generalized sense of \cite{ACF84}, namely, for every $\xi\in C_0^1(D;\mathbb{R}^2)$,
	\begin{align*}
	0 &= \lim_{\epsilon\to0+}\int_{D\cap\partial\{u>\epsilon\}} \left( -G(|\nabla u^+|^2) + G(\lambda_+^2) \right)(\xi\cdot\nu_\epsilon)d\mathcal{S} \\
	& \quad + \lim_{\delta\to0-}\int_{D\cap\partial\{u<\delta\}} (-|\nabla u^-|^2+\lambda_-^2)(\xi\cdot\nu_\delta)d\mathcal{S},
	\end{align*}
	where $\nu_\epsilon$ and $\nu_\delta$ denote the outward unit normals to the corresponding level sets.
\end{prop}

\begin{proof}
	We first derive the governing equations for $u$. Let $v=u+t\phi$ with $\phi\in C_0^1(D\cap\{u>0\})$ and $t$ small enough. Then
	$$\mathcal{J}(u+t\phi)=\int_D \left( F(|\nabla u|^2 + t^2|\nabla\phi|^2 +2t\nabla u\cdot\nabla\phi) + G(\lambda_+^2)\chi_{\{u+t\phi>0\}} \right)dx.$$
	The minimality of $u$ yields
	\begin{align*}
	0 &= \frac{d}{dt}J(u+t\phi)\Bigg|_{t=0} \\
	&=\int_D H(|\nabla u|^2 + t^2|\nabla\phi|^2 + 2t\nabla u\cdot\nabla\phi)(2\nabla u\cdot\nabla\phi + 2t|\nabla\phi|^2) dx \Bigg|_{t=0} \\
	&=2\int_D H(|\nabla u|^2)\nabla u\cdot\nabla\phi dx,
	\end{align*}
	which implies that
	$$div\left(\frac{1}{\rho(|\nabla u|^2)}\nabla u\right)=0 \quad \text{in} \quad D\cap\{u>0\}.$$
	
	Take $v=u+t\phi$ with $\phi\in C_0^1(D\cap\{u<0\})$ and $t$ small enough, it is straightforward to deduce that
	$$\Delta u =0 \quad \text{in} \quad D\cap\{u<0\}.$$
	
	Next we derive the free boundary conditions for $u$ through domain variation. Take $y=x+t\xi(x)$ with $\xi\in C_0^1(D;\mathbb{R}^2)$, and let $u_t(y) = u(x)$. We compute
	\begin{align*}
	\mathcal{J}(u_t) &= \int_D \left( F(|\nabla u_t^+|^2) + |\nabla u_t^-|^2 + G(\lambda_+^2)\chi_{\{u_t>0\}} + \lambda_-^2\chi_{\{u_t<0\}} \right)dx \\
	&= \int_D \left[ F(|\nabla u^+|^2-2t\nabla u^+ D\xi \nabla u^+ + o(t)) + |\nabla u^-|^2 -2t\nabla u^- D\xi \nabla u^- + o(t) \right. \\
	&\quad \left. +G(\lambda_+^2)\chi_{\{u>0\}} + \lambda_-^2\chi_{\{u<0\}}  \right](1+t div\xi + o(t)) dx.
	\end{align*}
	Since $u$ is a minimizer of $\mathcal{J}(u)$ in $D$, we have
	\begin{align*}
	0 &= \frac{d}{dt}J(u_t)\Bigg|_{t=0} \\
	&=\int_D \left[ \left( F(|\nabla u^+|^2) + |\nabla u^-|^2 + G(\lambda_+^2)\chi_{\{u>0\}} + \lambda_-^2\chi_{\{u<0\}} \right)div\xi \right. \\
	&\qquad \left. - 2H(|\nabla u^+|^2)\nabla u^+ D\xi \nabla u^+ - 2\nabla u^- D\xi \nabla u^- \right] dx,
	\end{align*}
	Hence for almost every $\epsilon>0$, we have
	\begin{align*}
	&\quad \int_{D\cap\{u>\epsilon\}} \left[ \left( F(|\nabla u^+|^2)+G(\lambda_+^2) \right)div\xi - 2H(|\nabla u^+|^2)\nabla u^+D\xi\nabla u^+ \right]dx \\
	&= \int_{D\cap\{u>\epsilon\}} \left[ div\left( F(|\nabla u^+|^2) + G(\lambda_+^2) \right)\xi - 2H(|\nabla u^+|^2)(\xi\cdot\nabla u^+)\nabla u^+ \right]dx \\
	&=\int_{D\cap\partial\{u>\epsilon\}}  \left( -G(|\nabla u^+|^2) + G(\lambda_+^2) \right)(\xi\cdot\nu_\epsilon)d\mathcal{S},
	\end{align*}
	where $d\mathcal{S}$ denotes the $1$-dimensional volume element (i.e., arc length). Similarly, for $\delta<0$,
	\begin{align*}
	&\quad \int_{D\cap\{u<\delta\}} \left[ \left( |\nabla u^-|^2 + \lambda_-^2 \right)div\xi - 2\nabla u^-D\xi\nabla u^- \right]dx \\
	&=\int_{D\cap\partial\{u<\delta\}}  (-|\nabla u^-|^2+\lambda_-^2)(\xi\cdot\nu_\delta)d\mathcal{S}.
	\end{align*}
	Taking the limit $\epsilon\to0+, \delta\to0-$, the two integrals converge by dominated convergence. Thus we get the asserted conclusion. On smooth portion of the free boundary, the variational equality reduces to the classical Bernoulli conditions stated above.
\end{proof}

\begin{rem}
	Both $u^\pm$ are subsolutions to their phase equations in $D$, respectively. Indeed, for any nonnegative $\phi\in C_0^1(D)$ and $\eta_\epsilon(t)=\min\{(t-\epsilon)^+/\epsilon,1\}$, then we have
	$$\int_D \eta_\epsilon(u^+) H(|\nabla u^+|^2)\nabla u^+\cdot\nabla\phi\leq0.$$
	Letting $\epsilon\to 0$ yields the desired inequality. The argument for $u^-$ is analogous.
\end{rem}

Moreover, a threshold condition for points on each free boundary follows from a first-order one-sided domain variation as in \cite{DPSV21}, Lemma 2.2.

\begin{lem}[Threshold condition] \label{lem7}
	Suppose that $u$ is a minimizer of $\mathcal{J}(u)$ in $D$. Then there holds the threshold condition
	\begin{equation*}
	\begin{cases}
	|\nabla u^+|\geq\lambda_+ & \text{on} \quad \partial\{u>0\}\cap D, \\
	|\nabla u^-|\geq\lambda_- & \text{on} \quad \partial\{u<0\}\cap D
	\end{cases}
	\end{equation*}
	in the variational sense. Namely, for any $\xi\in C_0^1(D;\mathbb{R}^2)$ satisfying that for $T_t(x):=x+t\xi(x)$,
	\begin{enumerate}
		\item if $T_t(\{u>0\})\subset\{u>0\}$ for all sufficiently small $t>0$, then
		$$0\leq\lim_{\epsilon\to0+}\int_{D\cap\partial\{u>\epsilon\}}  \left( -G(|\nabla u^+|^2) + G(\lambda_+^2) \right)(\xi\cdot\nu_\epsilon)d\mathcal{S};$$
		\item if $T_t(\{u<0\})\subset\{u<0\}$ for all sufficiently small $t>0$, then
		$$0\leq\lim_{\delta\to0-}\int_{D\cap\partial\{u<\delta\}}  (-|\nabla u^-|^2+\lambda_-^2)(\xi\cdot\nu_\delta)d\mathcal{S}.$$
	\end{enumerate}
\end{lem}

\begin{proof}
	Suppose that $T_t(\{u>0\})\subset\{u>0\}$ for all sufficiently small $t>0$. Then take the competitor $v_t=u^+\circ T_t^{-1} - u^-$, and the variational calculation of $\frac{d}{dt}\mathcal{J}(v_t)\Big|_{\{t=0\}}$ gives the asserted conclusion. In the case $T_t(\{u<0\})\subset\{u<0\}$ for all sufficiently small $t>0$, use $v_t=u^+ - u^-\circ T_t^{-1}$.
\end{proof}

\subsection{Non-degeneracy of the minimizer} \label{s2-2}

The non-degeneracy property of the minimizer $u$ relies on the fact that each of the two phases $\{u>0\}$ and $\{u<0\}$ is optimal with respect to one-sided inwards perturbations\footnote{See \cite{V23}, Chapter 4, for further clarification.}. It was proved in \cite{ACF84} for two-phase Laplacian operators, and in \cite{ACF84-2} for one-phase quasilinear operators. Our proof combines the two approaches.

\begin{lem} \label{lem-nondeg}
	Suppose $u$ is a minimizer of $\mathcal{J}(u)$ in $D$. Then for any $B_r(x_0)\subset D$ and any $0<\kappa<1$, there exists a constant $C=C(\lambda_\pm,\kappa,H_m,H_M)$ such that if
	$$\frac1r\left( \fint_{B_r(x_0)} \left( u^\pm \right)^2 dx \right)^{1/2} \leq C,$$
	then $u^\pm\equiv0$ in $B_{\kappa r}(x_0)$.
\end{lem}

\begin{proof}
	We only focus on the statement for $u^+$; for $u^-$, the argument for the Laplacian is referred to \cite{ACF84}.
	
	Take for simplicity that $x_0=0$ and $r=1$; otherwise, we work with the scaled function $u_r=\frac{u(x_0+rx)}{r}$. Denote
	$$\gamma:=\left( \fint_{B_1} (u^+)^2 dx \right)^{1/2}.$$
	Since $u^+$ is a weak subsolution of $div\left( H(|\nabla u^+|^2)\nabla u^+ \right)=0$ in $B_1$, the local boundedness estimate gives
	$$\sup_{B_{\sqrt{\kappa}}}u^+\leq C\gamma$$
	for $C=C(\kappa,H_m,H_M)$. Set $E=B_{\sqrt{\kappa}}\setminus\overline{B_\kappa}$ and $m=\sup_{B_{\sqrt{\kappa}}}u^+$. Define $w=0$ in $B_\kappa$ and
	$$w(x)=m\frac{\log(|x|/\kappa)}{\log(\sqrt{\kappa}/\kappa)}
	\quad\text{in} \quad E.$$
	Since $\Delta w=0$ in $E$ and $H'\geq0$, we have
	$$div \left(H(|\nabla w|^2)\nabla w\right)
	=2H'(|\nabla w|^2)|\nabla w|^2\,\partial_{rr}w\leq0 \quad\text{in} \quad E.$$
	Moreover,
	$$|\nabla w|=\frac{m}{\kappa\log(\sqrt{\kappa}/\kappa)} \leq C_\kappa\gamma \quad \text{on} \quad \partial B_\kappa.$$
	As $w=m\geq u^+$ on $\partial B_{\sqrt{\kappa}}$, the function $v=\min\{u^+,w\}-u^-$ in $B_{\sqrt{\kappa}}$, extended by $u$ outside $B_{\sqrt{\kappa}}$, is an admissible competitor. Set $\zeta=(u^+-w)^+$. By minimality and the convexity of $p\mapsto F(|p|^2)$,
	\begin{align*}
	I_\kappa
	&:=\int_{B_\kappa} \left(F(|\nabla u^+|^2)+G(\lambda_+^2)\chi_{\{u>0\}}\right) dx \\
	&\leq \int_{E\cap\{u^+>w\}} \left(F(|\nabla w|^2)-F(|\nabla u^+|^2)\right) dx \\
	&\leq -2\int_E H(|\nabla w|^2)\nabla w\cdot\nabla\zeta dx \\
	&\leq C_\kappa\gamma\int_{\partial B_\kappa}u^+ d\mathcal{S}.
	\end{align*}
	The last inequality follows by integration by parts. Moreover, there hold that
	$$I_\kappa\geq G(\lambda_+^2)|\{u>0\}\cap B_\kappa| \quad \text{and} \quad I_\kappa\geq H_m\int_{B_\kappa}|\nabla u^+|^2dx.$$
	Thus
	$$\int_{B_\kappa}|\nabla u^+|dx\leq|\{u>0\}\cap B_\kappa|^{1/2}\Vert \nabla u^+ \Vert_{L^2(B_\kappa)}\leq CI_\kappa.$$
	The trace inequality then gives
	$$\int_{\partial B_\kappa}u^+ d\mathcal{S} \leq C_\kappa\int_{B_\kappa} \left(|\nabla u^+|+u^+\right) dx \leq C(1+\gamma)I_\kappa,$$
	where we have used $\sup_{B_\kappa}u^+\leq C_\kappa\gamma$. Thus $I_\kappa\leq C\gamma(1+\gamma)I_\kappa$. This assertion implies that
	$$u^+\equiv0 \quad \text{in} \quad B_\kappa$$
	provided $\gamma$ is chosen sufficiently small, which completes the proof.
\end{proof}

It is important to highlight that for linear two-phase problem \cite{ACF84,DPSV21,DJ24}, the Lipschitz regularity of the minimizer follows immediately after obtaining the non-degeneracy. The standard technique of ACF monotonicity formula, originating in \cite{ACF84} and developed in \cite{CJK02,CS05,MP11}, cannot be applied to quasilinear-linear two phase problem. The uniform boundedness of $|\nabla u|$ will be proved using the strategy of \cite{DP05,BF24} for $p$-Laplace operator and the rule of ``flatness implies $C^{1,\gamma}$" established in Section \ref{s5}.

\subsection{Viscosity solutions}

In this section, we prove that the minimizers of $\mathcal{J}$ satisfy the viscosity boundary conditions needed for the rule of ``flatness implies $C^{1,\gamma}$". Our formulation follows that of De Philippis, Spolaor and Velichkov \cite{DPSV21}.

\begin{lem} \label{vis}
	Let $u$ be a minimizer of $\mathcal{J}(u)$ in $D$. Then $u$ satisfies the following viscosity conditions on the free boundary.
	
	For a \emph{comparison function} $Q\in C^2(\{Q\neq0\}\cap D)\cap C^1(\overline{\{Q>0\}}\cap D) \cap C^1(\overline{\{Q<0\}}\cap D)$ with smooth manifolds $\partial\{Q>0\}$ and $\partial\{Q<0\}$,
	\begin{enumerate}
		\item (viscosity boundary condition for supersolutions) if $Q$ touches $u$ from below at a free boundary point $x_0$, then
		\begin{align*}
		& |\nabla Q^+|\leq\lambda_+ & \text{if} \ x_0\in\Gamma_{\rm op}^+, \\
		& |\nabla Q^-|\geq\lambda_- \ \text{and} \ Q^+\equiv0 & \text{if} \ x_0\in\Gamma_{\rm op}^-, \\
		& |\nabla Q^-|\geq\lambda_- \ \text{and} \ G(|\nabla Q^+|^2) - |\nabla Q^-|^2 \leq G(\lambda_+^2)- \lambda_-^2 & \text{if} \ x_0\in\Gamma_{\rm tp};
		\end{align*}
		\item (viscosity boundary condition for subsolutions) if $Q$ touches $u$ from above at a free boundary point $x_0$, then
		\begin{align*}
		& |\nabla Q^+|\geq\lambda_+ \ \text{and} \ Q^-\equiv0 &\text{if} \ x_0\in\Gamma_{\rm op}^+, \\
		& |\nabla Q^-|\leq\lambda_- & \text{if} \ x_0\in\Gamma_{\rm op}^-, \\
		& |\nabla Q^+|\geq\lambda_+ \ \text{and} \ G(|\nabla Q^+|^2) - |\nabla Q^-|^2 \geq G(\lambda_+^2)- \lambda_-^2 & \text{if} \ x_0\in\Gamma_{\rm tp}.
		\end{align*}
	\end{enumerate}
\end{lem}

To avoid using two-phase Lipschitz regularity or the classification of blow-up limit at this stage, we follow the strategy of Bayrami and Fotouhi \cite{BF24} by controlling coherent growth at two-phase boundary points.

\begin{lem} \label{lem-coh}
	Let $u$ be a minimizer of $\mathcal{J}(u)$ in $D$. Let $x_0\in\Gamma_{\rm tp}$ and $r_0>0$ be small such that $B_{r_0}(x_0)\subset D$. If
	$$\sup_{B_r(x_0)}u^-\leq C_0r \quad (resp. \sup_{B_r(x_0)} u^+\leq C_0r)\quad \text{for all} \quad 0<r\leq r_0,$$
	then there exists $\sigma>0$ such that $\sup_{B_r(x_0)}u^+\leq \sigma C_0r$ (resp. $\sup_{B_r(x_0)}u^-\leq \sigma C_0r$) for all $0<r\leq r_0$.
\end{lem}

\begin{proof}
	We only demonstrate one of the claims; the other follows in an analogous way. Assume that $\sup_{B_r(x_0)}u^-\leq C_0r$. Translate $x_0$ to the origin $0$ and set $S(k):=\sup_{B_{2^{-k}}}|u|$ for every positive integer $k$ with $2^{-k}\leq r_0$. We claim that there is $\sigma>0$ such that
	\begin{equation} \label{e02}
	S(k+1)\leq\max\left\{ \frac{\sigma C_0}{2^{k+1}}, \frac12 S(k). \right\}
	\end{equation}
	To prove this, we argue by contradiction that there is a sequence of integers $k_j$ with $j=1,2,...$, such that
	\begin{equation} \label{e03}
	S(k_j+1)>\max\left\{ \frac{j}{2^{k_j+1}}, \frac12 S(k_j). \right\}
	\end{equation}
	The boundedness of $u$ implies that $k_j\to\infty$ as $j\to\infty$. Moreover, \eqref{e03} shows that
	$$\sigma_j:=\frac{2^{-k_j}}{S(k_j+1)}\leq\frac{2}{j}\to0 \quad \text{as} \quad j\to\infty.$$
	Now introduce the scaled functions
	$$v_j(x):=\frac{u(2^{-k_j}x)}{S(k_j+1)},$$
	for $x\in B_1$. It follows that $v_j(0)=0$, $\sup_{B_1}|v_j|\leq2$, $\sup_{B_{1/2}}|v_j|=1$, and $v_j^- \leq \frac{2^{-k_j}C_0}{S(k_j+1)}<\frac{2C_0}{j}\to0$ as $j\to\infty$. Furthermore, $v_j$ minimizes
	$$\mathcal{J}_j:=\int_{B_1} \left( \sigma_j^2 F(|\nabla v_j^+|^2/\sigma_j^2) + |\nabla v_j^-|^2 + \sigma_j^2G(\lambda_+^2)\chi_{\{v_j>0\}} + \sigma_j^2\lambda_-^2\chi_{\{v_j<0\}} \right)dx.$$
	Hence for $B_R\Subset B_1$ and $w-v_j\in W_0^{1,2}(B_R)$, there exists $C>0$ independent of $j$ such that
	$$\int_{B_R} |\nabla v_j|^2 \leq C\int_{B_R} |\nabla w|^2 dx + C\sigma_j^2R^2.$$
	Here we have used the structural condition $H_m s^2 \leq F(s^2)\leq H_M s^2$ in the above inequality. By \cite{GG84}, Section 3,4,5, after passing to a subsequence we have
	$$v_j\to v_\infty \quad \text{weakly in $W_{loc}^{1,2}(B_1)$ and locally uniformly in $B_1$}.$$
	Denote $F_j(s):=\sigma_j^2 F(s/\sigma_j^2)$, the boundedness and the monotonicity of $H(s)$ imply that $H_0:=\lim_{s\to\infty}H(s)$ exists. Hence for every $\delta>0$, choose $s_\delta>0$ such that $0\leq H_0-H(s)\leq\delta$ for any $s\geq s_\delta$. Then for all $s\geq0$,
	$$0\leq H_0s-F_j(s)=\sigma_j^2\int_0^{s/\sigma_j^2}(H_0-H(t))dt\leq C\sigma_j^2+\delta s,$$
	where $C=\int_0^{s_\delta}(H_0-H(t))dt$ is uniformly on $j$.
	
	Now define $z_j:=\sqrt{H_0}v_j^+ - v_j^-$, then $z_j\to z_\infty:=\sqrt{H_0}v_\infty^+ - v_\infty^-$ weakly in $W_{loc}^{1,2}(B_1)$ and locally uniformly in $B_1$. Since for any $B\Subset B_1,$
	$$\mathcal{J}_j(v_j)=\int_{B}|\nabla z_j|^2 dx + o(1)$$
	by letting $j\to\infty$ and then $\delta\to0$. For $t\in\mathbb{R}$ and $\phi\in C_0^\infty(B)$, compare $v_j$ with $\frac{1}{\sqrt{H_0}}(z_j+t\phi)^+ - (z_j+t\phi)^-$, we have
	$$\int_{B}|\nabla z_j|^2 dx\leq\int_{B}|\nabla (z_j+t\phi)|^2 dx + o(1).$$
	Letting $j\to\infty$ and $t\to0$, we obtain
	$$\int_{B}\nabla z_\infty\cdot\nabla\phi dx=0.$$
	Thus $z_\infty$ is harmonic in $B$. Moreover, $z_\infty\geq0$ since $v_j^-\to0$. Noticing that $z_\infty(0)=0$, the maximum principle implies that $z_\infty\equiv0$ in $B$; namely, $v_\infty\equiv0$. This contradicts the assertion that $\sup_{B_{1/2}}|v_j|=1$. This proves \eqref{e02}.
	
	Let $k_0$ be the first index such that $2^{-k_0}\leq r_0$. Enlarging $\sigma$ to satisfy $2^{k_0}\sup_{B_{r_0}(x_0)}|u|\leq\sigma C_0$, and we obtain by induction that $S(k)\leq\sigma C_2 2^{-k}$ for every $k\geq k_0$. Hence $\sup_{B_r(x_0)}|u|\leq2\sigma C_0r$ for all $0<r\leq r_0$, as claimed.
\end{proof}

The following lemma provides a half-plane expansion for the two phases respectively without invoking the corresponding $p$-harmonic expansion.

\begin{lem} \label{lem-expan}
	Let $w\in C(B_1)\cap W^{1,2}(B_1)$ be a nonnegative function in $B_1$ satisfying either
	$$\operatorname{div}(H(|\nabla w|^2)\nabla w)\geq0 \quad \text{in} \quad B_1$$
	or
	$$\Delta w\geq0 \quad \text{in} \quad B_1,$$
	with $w=0$ on $\{x_2\leq0\}$ and $w\leq a x_2^+$ and $a>0$.
	If $w(rx)/r$ is locally uniformly precompact as $r\to0+$, then $w=\gamma x_2^++o(|x|)$ for some $0\leq\gamma\leq a$.
\end{lem}

\begin{proof}
	We prove the assertion only for the quasilinear operator. Without loss of generality, take $\nu=(0,1)$ for simplicity and set
	$$M(r):=\sup_{B_r^+}\frac{w(x)}{x_2}, \quad \gamma=\lim_{r\to0+}M(r),$$
	where $B_r^+$ denotes $B_r\cap\{x_2>0\}$. Noticing that $M(r)\leq a$ and $M(r)$ is non-decreasing in $r$, the limit $\gamma\leq a$ exists.
	
	Now assume
	$$w_k(x):=\frac{w(r_kx)}{r_k}\to W(x) \quad \text{locally uniformly as} \quad r_k\to0+.$$
	Since $0\leq w_k(x)\leq M(r_kR)x_2^+$ for $x\in B_R^+$ and any fixed $R>0$, we have $0\leq W(x)\leq\gamma x_2^+$.
	
	If $\gamma=0$, then $w=o(|x|)$ and the desired conclusion follows immediately. Assume henceforth that $\gamma>0$.
	
	We claim that $W=\gamma x_2^+$, which implies that $w(x)=\gamma x_2^+ + o(|x|)$ through the blow-up process. Suppose towards a contradiction that $W(z)<\gamma z_2$ at some point $z=(z_1,z_2)$ with $z_2>0$. Set $R=|z|$, then by continuity we can choose $d>0$ and $0<\rho_d<z_2/2$ such that
	$$\gamma x_2 - W(x)\geq 2d \quad \text{in} \quad B_{\rho_d}(z).$$
	Choose $\psi(x)\in C_0^2(B_{\rho_d}(z))$ satisfying $0\leq\psi\leq1$ and $\psi(z)=1$. In particular, $\psi$ is defined on $\mathbb{R}^2$ and vanished near $\{x_2=0\}$. Let $c_k=M(r_kR)$, then the uniform convergence of $w_k$ gives
	$$c_k x_2 - w_k(x)\geq d \quad \text{in} \quad \overline{B_{\rho_d}(z)}.$$
	For $0<\delta<\min\left\{ d,\frac{\gamma(z_2-\rho_d)}{2} \right\}$ and sufficiently large $k$, define
	$$g_k(x)=c_kx_2 - \delta\psi(x),$$
	which satisfies that
	$$w_k\leq g_k\leq c_k x_2 \quad \text{on} \quad \partial B_R^+ \quad \text{and} \quad g_k\geq\frac{\gamma}{2}x_2 \quad \text{on} \quad \partial B_R^+.$$
	Consider the auxiliary functions $h_k$ minimizing
	\begin{equation} \label{e15}
	\int_{B_R^+} F(|\nabla h_k|^2) dx
	\end{equation}
	with $h_k = g_k$ on $\partial B_R^+$. The comparison principle and the maximum principle imply
	$$w_k\leq h_k \leq c_kx_2 \quad \text{in} \quad B_R^+ \quad \text{and} \quad h_k\geq\frac{\gamma}{2}x_2 \quad \text{in} \quad B_R^+.$$
	Define
	$$g(x)=\gamma x_2 - \delta\psi(x)$$
	and let $h$ minimize \eqref{e15} with $h=g$ on $\partial B_R^+$. Then the comparison principle yields that
	$$\Vert h_k - h \Vert_{L^\infty(B_R^+)}\leq R|c_k-\gamma|\to 0$$
	as $k\to\infty$. Moreover, since the matrix $D_p\left( H(|p|^2)p \right)$ is uniformly bounded below and above for $p=\nabla h_j$, the Schauder estimate implies that $h_k\to h$ in $C^1(\overline{B_{R/4}^+})$. Meanwhile, by comparison,
	$$h\leq\gamma x_2 \quad \text{in} \quad \overline{B_R^+}.$$
	The strong maximum principle and the Hopf boundary lemma implies that $\partial_2 h(0)<\gamma$. Hence there exists $\epsilon>0$ and $r_\epsilon\in(0,R/4)$ such that $\partial_2 h_k\leq\gamma-\epsilon$ in $B_{r_\epsilon}^+$ for sufficiently large $k$. This indicates that
	$$w_k(x)\leq h_k(x)\leq (\gamma-\epsilon)x_2 \quad \text{in} \quad B_{r_\epsilon}^+.$$
	Rescaling back, we obtain $M(r_k r_\epsilon)\leq\gamma-\epsilon$, contradicting with the definition of $\gamma$.
\end{proof}

Now we can give the proof of Lemma \ref{vis}.

\begin{proof}[Proof of Lemma \ref{vis}]
	We first justify the compactness of the minimizers needed below, without assuming Lipschitz regularity. Let $z_k$ be minimizers of $\mathcal{J}$ in $D\subset\mathbb{R}^2$. Suppose that $z_k$ are uniformly bounded in $W_{loc}^{1,2}(D)\cap L^\infty(D)$. From Lemma \ref{holder}, $z_k$ have uniform local H\"older bounds. Thus there exists a function $z_\infty$ such that $z_k\to z_\infty$ weakly in $W_{loc}^{1,2}(D)$ and locally uniformly in $D$ after passing to a subsequence. For every ball $B\Subset D$, $z_\infty$ satisfies
	$$\mathcal{J}(z_\infty,B)\leq\liminf_{k\to\infty}\mathcal{J}(z_k,B).$$
	By the local weak-* compactness of Radon measures and a diagonal argument, there exists a further subsequence that
	$$\mu_k\stackrel{*}{\rightharpoonup} \mu \quad \text{locally as Radon measures,}$$
	where $\mu_k(E):=\int_E |\nabla z_k|^2dx$. Choose any competitor $v$ such that $v-z_\infty$ is compactly supported in $D$. Choose $R>0$ satisfying $supp(v-z_\infty)\subset B_R$ and $\mu(\partial B_R)=0$. Then $v-z_\infty\in W_0^{1,2}(B_R)$. Extend $v$ by $z_\infty$ outside $B_R$, and define
	$$v_k=\eta_\delta v + (1-\eta_\delta)z_k$$
	for a cutoff function $\eta_\delta\in B_{R+\delta}$ such that $\eta_\delta\equiv1$ in $B_R$ and $|\nabla\eta_\delta|\leq\frac{C}{\delta}$. Then the minimality of $z_k$ in $B_{R+\delta}$ yields
	\begin{align*}
	\mathcal{J}(z_k,B_R)\leq &\mathcal{J}(v,B_R) \\
	&+C\int_{B_{R+\delta}\backslash B_R}\left( |\nabla z_k|^2+|\nabla z_\infty|^2+\frac{|z_k-z_\infty|^2}{\delta^2} + G(\lambda_+^2)+\lambda_-^2 \right)dx,
	\end{align*}
	where we have used assumption \eqref{cond}. Let first $k\to\infty$ and then $\delta\to0$, it shows that
	$$\limsup_{k\to\infty}\mathcal{J}(z_k,B_R)\leq\mathcal{J}(v,B_R).$$
	Hence $z_\infty$ is a minimizer of $\mathcal{J}$ in $B_R$. The arbitrariness of the competitor $v$ further implies the minimality of $z_\infty$ in $D$.
	
	We now consider the comparison function $Q=a((x-x_0)\cdot\nu)^+ - b((x-x_0)\cdot\nu)^- + o(|x|)$ for $a=|\nabla Q^+(x_0)|$, $b=|\nabla Q^-(x_0)|$ and some $\nu\in\partial B_1$. We divide the proof into three cases.
	
	\emph{Case 1. $Q$ touches $u$ from below at $x_0\in\Gamma_{\rm tp}$.}
	
	In this case, the non-degeneracy of $u$ implies that $b>0$, and $u^-\leq Q^-$ near $x_0$. Thus $\sup_{B_r(x_0)} u^-\leq Cr$ in any $B_r(x_0)\subset D$. By Lemma \ref{lem-coh}, there exists $\sigma>0$ such that $\sup_{B_r(x_0)} u^+\leq C_1 r$ with $C_1=\sigma C$. After passing to a subsequence, the standard Caccioppoli estimate implies the scaled function
	$$\frac{u(x_0+r_kx)}{r_k}\to U(x)$$
	locally uniformly in $\mathbb{R}^2$ with $|U(x)|\leq C_1|x|$. Moreover, since $\frac{Q(x_0+r_kx)}{r_k}\leq\frac{u(x_0+r_kx)}{r_k}$, we have $a(x\cdot\nu)^+ - b(x\cdot\nu)^- \leq U$ and $0\leq U^-\leq b(x\cdot\nu)^-$. From Lemma \ref{lem-expan} (i) with the Laplace operator,
	$$U^-=\beta(x\cdot\nu)^- + o(|x|), \quad 0<\beta\leq b.$$
	A further blow-up yields
	$$\frac{U(s_kx)}{s_k}\to V$$
	locally uniformly in $\mathbb{R}^2$ with $V^-(x) = \beta(x\cdot\nu)^-$. Since $V$ is a global minimizer of $\mathcal{J}$, we have $\beta\geq\lambda_-$.
	
	Now if $a=0$, from the inequality $b\geq\beta\geq\lambda_-$, we have
	$$G(0)-b^2\leq G(\lambda_+^2)-\lambda_-^2$$
	and the desired conclusion follows.
	
	Suppose $a>0$. We claim that $V^+(x)\leq C(x\cdot\nu)^+$ in $\mathbb{R}^2$ for some $C>0$. Indeed, let $P_R:=-R\nu$ and $D_R:=B_{2R}(P_R)\cap\{x\cdot\nu>0\}$, and define
	$$\Psi_R(x)=kR\log\frac{|x-P_R|}{R}\geq0 \quad \text{in} \quad D_R$$
	with $k=\frac{3C_1}{\log2}$. Direct calculation shows
	$$div\left( \frac{1}{\rho(|\nabla\Psi_R|^2)}\nabla\Psi_R \right)=-\frac{2(kR)^3}{r^4}H'\left( \frac{(kR)^2}{r^2} \right)\leq0.$$
	Comparison principle yields $V\leq\Psi_R$ in $D_R$. Letting $R\to\infty$, we obtain $V\leq k(x\cdot\nu)$. Applying Lemma \ref{lem-expan} (i) to $V^+$, there exists $\alpha\geq a$ such that $V^+=\alpha(x\cdot\nu)^+ + o(|x|)$. After further blow-up process,
	$$\frac{V(t_kx)}{t_k}\to W=\alpha(x\cdot\nu)^+ - \beta(x\cdot\nu)^-$$
	locally uniformly in $\mathbb{R}^2$. It is now straightforward to check the desired conclusion
	$$b\geq\beta\geq\lambda_-, \quad G(a^2)-b^2\leq G(\alpha^2)-\beta^2 = G(\lambda_+^2)-\lambda_-^2.$$
	
	\emph{Case 2. $Q$ touches $u$ from above at $x_0\in\Gamma_{\rm tp}$.}
	
	In this case, the non-degeneracy of $u$ implies that $a>0$, and $u^+\leq Q^+$ in $D$. Similar argument as in Case 1 shows
	$$\frac{u(x_0+r_kx)}{r_k}\to U(x)\leq a(x\cdot\nu)^+ - b(x\cdot\nu)^-$$
	and $0\leq U^+\leq a(x\cdot\nu)^+$. From Lemma \ref{lem-expan}, $U^+ = \alpha(x\cdot\nu)^+ + o(|x|)$ with $0<\alpha\leq a$. A further blow-up process gives
	$$\frac{U(s_kx)}{s_k}\to V$$
	with $V^+ = \alpha(x\cdot\nu)^+$ and $\alpha\geq\lambda_+$.
	
	Now if $b=0$, from the inequality $a\geq\alpha\geq\lambda_+$,
	$$G(a^2)-b^2\geq G(\lambda_+^2)-\lambda_-^2.$$
	If $b>0$, since $Q$ touches $u$ from above, we have $V\leq b(x\cdot\nu)<0$ in $\{x\cdot\nu<0\}$. Hence $V^-$ is harmonic in $\{x\cdot\nu\}<0$ and by Liouville's Theorem, there exists $\beta\geq b$ such that $V^-=\beta(x\cdot\nu)^-$. Consequently,
	$$a\geq\alpha\geq\lambda_+, \quad G(a^2)-b^2\geq G(\alpha^2)-\beta^2 = G(\lambda_+^2)-\lambda_-^2.$$
	
	\emph{Case 3. $Q$ touches $u$ from below/above at $x_0\in\Gamma_{\rm op}^\pm$.}
	
	In this case, $Q$ touches $u$ at the one-phase point $x_0\in\Gamma_{\rm op}^\pm$, and in a small neighborhood $u$ obtains many good properties such as Lipschitz regularity. The argument is analogous to the classical one-phase works \cite{ACF84-2,V23}, and we omit the details here.
\end{proof}

\subsection{Blow-up sequences} \label{s2-4}

Let $u$ be a minimizer of $\mathcal{J}(u)$ in $D$ and $x_0\in\Gamma_{\rm tp}$. We consider its blow-up sequence at $x_0$,
\begin{equation} \label{blowup}
u_k(x):=\frac{u(x_0+r_kx)}{r_k},
\end{equation}
as $r_k\to0+$ satisfying $x_0+r_kx\Subset D$. In classical works \cite{AC81,ACF84,ACF84-2}, the uniform convergence of $u_k$ to a blow-up limit $u_0$ up to a subsequence follows directly from the Lipschitz regularity of $u$ via the Ascoli-Arzela lemma. In this paper, the convergence
$$u_k\to u_0 \ \text{strongly in $W^{1,2}_{loc}(\mathbb{R}^2)$ and locally uniformly in $\mathbb{R}^2$}$$
also holds once the Lipschitz regularity of $u$ is proved.

\begin{lem}
	Suppose that the Lipschitz function $u$ is a minimizer of $\mathcal{J}$ in $D$ and $x_0\in\Gamma_{\rm tp}$. Then the blow-up sequence defined in \eqref{blowup} converges, up to a subsequence, to a blow-up limit $u_0$ strongly in $W^{1,2}_{loc}(\mathbb{R}^2)$ and locally uniformly in $\mathbb{R}^2$. Moreover, $u_0$ is a global minimizer of $\mathcal{J}$ in $\mathbb{R}^2$.
\end{lem}

\begin{proof}
	The Lipschitz regularity of $u$ gives the weak convergence of $u_k$ in $W^{1,2}_{loc}(\mathbb{R}^2)$ to $u_0$ after extracting a subsequence. Moreover, the convergence is locally uniformly in $\mathbb{R}^2$ since $u_k$ is uniformly bounded in $W_{loc}^{1,\infty}(D_k)$, where $D_k:=\{x\in\mathbb{R}^2 \ | \ x_0+r_kx\in D\}$.
	
	Since $u_k^+$ is a subsolution in $D_k$, it holds that
	$$\mu_k:=div\left( H(|\nabla u_k^+|^2)\nabla u_k^+ \right)$$
	is a nonnegative Radon measure. Fix $\eta\in C_0^\infty(\mathbb{R}^2)$ and choose a nonnegative function $\zeta\in C_0^\infty(\mathbb{R}^2)$ equal to $1$ in a neighborhood of the support set $supp\eta$ of $\eta$. Then for sufficiently large $k$,
	\begin{equation} \label{e14}
	\mu_k(supp\eta)\leq\int_{D_k}\zeta d\mu_k=-\int_{D_k} H(|\nabla u_k^+|^2)\nabla u_k^+\cdot\nabla\zeta dx\leq C_\eta,
	\end{equation}
	where $C_\eta$ is a universal constant independent of $k$.
	
	Now consider the test function $\phi_k=\eta^2(u_k^+ - u_0^+)$. By \eqref{e14} we have
	\begin{align*}
	\left| \int_{D_k} H(|\nabla u_k^+|^2)\nabla u_k^+\cdot\nabla\phi_k dx \right| &=\left| -\int_{D_k}\phi_k d\mu_k \right| \\
	&\leq C_\eta\Vert\eta^2\Vert_{L^\infty(\mathbb{R}^2)}\Vert u_k^+ - u_0^+ \Vert_{L^\infty(supp\eta)} \\
	&\to0.
	\end{align*}
	Consequently, for any $X\Subset D_k\subset\mathbb{R}^2$,
	\begin{align*}
	&\quad \int_X \eta^2\left( H(|\nabla u_k^+|^2)\nabla u_k^+ - H(|\nabla u_0^+|^2)\nabla u_0^+ \right)\cdot(\nabla u_k^+ - \nabla u_0^+) dx \\
	&= -\int_X \phi_k d\mu_k - \int_X H(|\nabla u_0^+|^2)\nabla u_0^+\cdot\nabla\phi_k dx \\
	&\quad - 2\int_X \eta(u_k^+ -u_0^+)\left( H(|\nabla u_k^+|^2)\nabla u_k^+ - H(|\nabla u_0^+|^2)\nabla u_0^+ \right)\cdot\nabla\eta dx \\
	&\to 0.
	\end{align*}
	Moreover, \eqref{cond} implies that for any $p,q\in\mathbb{R}^2$,
	$$\left( H(|p|^2)p-H(|q|^2)q \right)\cdot(p-q)\geq H_m|p-q|^2.$$
	Hence it follows that
	$$\int_X |\nabla u_k^+ - \nabla u_0|^2 \eta^2 \to 0$$
	and thus the strong convergence in $W^{1,2}_{loc}(\mathbb{R}^2)$ holds. The remaining part about the minimality of $u_0$ follows analogously as in \cite{V23}, chapter 6. We omit the details for simplicity.
\end{proof}

Before closing this section, we introduce the two-plane solution
$$H_{\alpha,\nu}(x):=\alpha(x\cdot\nu)^+ - \beta(x\cdot\nu)^-$$
for $\alpha\geq\lambda_+$, $\beta\geq\lambda_-$ satisfying $G(\alpha^2) - \beta^2 = G(\lambda_+^2) - \lambda_-^2$ and $\nu\in\partial B_1$.

Two-plane solutions play a central role in the regularity theory of the two-phase free boundary, serving as the counterpart of half-plane solutions in the classical one-phase theory; see \cite{AC81,ACF84,ACF84-2,DPSV21,VW11}. We will prove in Section \ref{s4-1} that the blow-up sequence at every two-phase point $x_0\in\Gamma_{\rm tp}$ must converge to a two-plane solution.

\section{Lipschitz regularity of the minimizer} \label{s3}

In this section, we establish the optimal regularity of the minimizer $u$. It suffices to prove that
$$\Vert u \Vert_{L^\infty(B_r(x_0))} \leq Cr, \quad \text{$C$ independent of $x_0,r$}$$
for any $x_0\in\Gamma_{\rm tp}$, since the uniform Lipschitz regularity of $u$ across one-phase free boundaries $\Gamma_{\rm op}^\pm$ has been established; see \cite{AC81,ACF84-2,V23}.

The main classical method is based on the ACF-monotonicity formula, whereas it is not available in quasilinear-linear problem as stated in Section \ref{s1}. We instead refer to the strategy proposed in \cite{BF24,DK18} by a dichotomy argument, utilizing the rule of ``flatness implies $C^{1,\eta}$" built in Section \ref{s5}.

\begin{lem} \label{dichotomy1}
	Let $u$ be a minimizer of $\mathcal{J}(u)$ in $D$ and $0\in\Gamma_{\rm tp}$. Then there exists constants $L,C>0$ and $0<\delta<\frac14$ such that one of the following alternative holds:
	\begin{enumerate}[label=(\roman*)]
		\item $u$ is Lipschitz in $B_\delta$ and
		\begin{equation} \label{e06}
		|\nabla u|\leq C\max\{ \Vert u \Vert_{L^\infty(B_1)},L \} \quad \text{in} \quad B_\delta.
		\end{equation}
		\item It holds for $u$ that
		\begin{equation} \label{e07}
		\frac{1}{\delta}\Vert u \Vert_{L^\infty(B_\delta)}\leq\frac12\max\{ \Vert u \Vert_{L^\infty(B_1)},L \}.
		\end{equation}
	\end{enumerate}
\end{lem}

\begin{proof}
	Fix the constants $0<\delta<\frac14$ and $C>0$ to be chosen below. Assume by contradiction that there exists a sequence of $L_j\to\infty$ and a sequence of minimizers $u_j$ that satisfy neither (i) nor (ii). Let $C_j:=\max\{ \Vert u_j \Vert_{L^\infty(B_1)},L_j \}\to\infty$ and define
	$$\tilde{u}_j:=\frac{u_j}{C_j}.$$
	Then $\tilde{u}_j$ satisfies
	$$\Vert \tilde{u}_j \Vert_{L^\infty(B_1)}\leq1 \quad \text{and} \quad \Vert \tilde{u}_j \Vert_{L^\infty(B_\delta)}\geq\frac{\delta}{2},$$
	and $\tilde{u}_j$ is a minimizer of
	$$\mathcal{J}_j(u)=\int_{B_1} \left( F_j(|\nabla u^+|^2) + |\nabla u^-|^2 +\frac{1}{C_j^2}G(\lambda_+^2)\chi_{\{u>0\}} + \frac{1}{C_j^2}\lambda_-^2\chi_{\{u<0\}} \right)dx,$$
	where $F_j(|\nabla u^+|^2)=\frac{F(C_j^2|\nabla u^+|^2)}{C_j^2}$. The standard Caccioppoli estimate gives
	$$\int_{B_r}|\nabla \tilde{u}_j|^2 dx \leq\frac{C}{(s-r)^2}\int_{B_s}|\tilde{u}_j|^2 dx$$
	for $0<r<s<1$. Moreover, similar argument as in Lemma \ref{holder} gives the uniform H\"older estimate of $\tilde{u}_j$ independent of $j$. Hence there exists a function $u_\infty$ such that $\tilde{u}_j\to u_\infty$ weakly in $W_{loc}^{1,2}(B_1)$ and locally uniformly in $B_1$. Arguing as in the proof of Lemma \ref{lem-coh}, the function $v_j=\sqrt{H_0}\tilde{u}_j^+ - \tilde{u}_j^-$ converges to $v_\infty=\sqrt{H_0}u_\infty^+ - u_\infty^-$ weakly in $W_{loc}^{1,2}(B_1)$ and locally uniformly in $B_1$, and $v_\infty$ is harmonic in any $B\Subset B_1$. Thus, for all $0<r\leq\frac14$,
	\begin{equation} \label{e04}
	\sup_{B_r} |v_\infty(x) - \nabla v_\infty(0)\cdot x| \leq c_2 r^{1+\eta}
	\end{equation}
	for some $c_2>0$ and $0<\eta<1$. Denote $m:=\min\{ \sqrt{H_0},1 \}$ and We distinguish two cases.
	
	\emph{Case 1. $|\nabla v_\infty(0)|\leq\frac{m}4$.}
	
	It is easy to deduce from \eqref{e04} that
	$$\frac{1}{\delta}\Vert v_\infty \Vert_{L^\infty(B_\delta)}\leq\frac{m}{4}+c_2\delta^\eta\leq\frac{m}{3},$$
	provided $\delta$ is sufficiently small. Scaling back to $u_j$, it shows that $u_j$ satisfies assertion (ii) for sufficiently large $j$, a contradiction.
	
	\emph{Case 2. $|\nabla v_\infty(0)|\geq\frac{m}{4}$.}
	
	In this case, \eqref{e04} shows that for every fixed $0<r\leq\frac14$,
	$$\limsup_{j\to\infty} \left\Vert \frac{v_j(rx)}{r} - \nabla v_\infty(0)\cdot x \right\Vert_{L^\infty(B_1)}\leq c_2 r^\eta.$$
	Set $\nu=\frac{\nabla v_\infty(0)}{|\nabla v_\infty(0)|}$, $\alpha=|\nabla v_\infty(0)|$. Let $\beta_j$ satisfy $G(C_j^2\frac{\alpha^2}{H_0}) - C_j^2\beta_j^2 = G(\lambda_+^2) - \lambda_-^2$, which implies that $\beta_j\to\alpha$. By the interior gradient estimate for $v_\infty$ and the lower bound $\alpha\geq\frac{m}{4}$, both slopes lie in a fixed interval $[L_0,L_1]\subset(0,\infty)$ for all large $j$. We may therefore choose $r$ in \eqref{e04} uniformly small enough to apply Lemma \ref{lem2} after recentering, and choose $\delta\leq\frac{r}{16}$ sufficiently small for Case 1.
	
	Denote
	$$P_j(x):=\frac{\alpha}{\sqrt{H_0}}(x\cdot\nu)^+ - \beta_j(x\cdot\nu)^-,$$
	then for sufficiently large $j$,
	$$\left\Vert \frac{\tilde{u}_j(rx)}{r} - P_j \right\Vert_{L^\infty(B_1)} \leq m^{-1}\left\Vert \frac{v_j(rx)}{r} - \nabla v_\infty(0)\cdot x \right\Vert_{L^\infty(B_1)} + \left| \beta_j-\alpha \right| \leq cr^\eta$$
	with some $c>0$. Transferring back to $\tilde{u}_j$ and notice that $\tilde{u}_j^+$ satisfies the uniformly elliptic equation
	$$div \left( H_j(|\nabla\tilde{u}_j^+|^2)\nabla\tilde{u}_j^+ \right)=0,$$
	and the free boundary conditions
	\begin{equation*}
	\begin{cases}
	G(C_j^2|\nabla \tilde{u}_j^+|^2) - C_j^2|\nabla \tilde{u}_j^-|^2 = G(\lambda_+^2) - \lambda_-^2 & \text{on} \quad \Gamma_{\rm tp}, \\
	C_j^2|\nabla \tilde{u}_j^\pm|^2 = \lambda_\pm^2 & \text{on} \quad \Gamma_{\rm op}^\pm.
	\end{cases}
	\end{equation*}
	The rescaled coefficients $H_j(t)=H(C_j^2t)$ satisfy
	$$H_m\leq H_j(t)\leq H_M, \qquad 0\leq tH_j'(t)\leq H_M$$
	for any $t\geq0$ and
	$$t^2|H''(t)|\leq H_M$$
	for a.e. $t\geq0$ uniformly in $j$. These estimates suffice to apply the rule of ``flatness implies $C^{1,\gamma}$"for the interior two-phase points established in Lemma \ref{lem2}, since the associated matrices $D_p\left( H_j(|p|^2)p \right)$ are uniformly elliptic and have uniformly bounded first derivatives on every fixed annulus separated from the origin. Moreover, $G_j'$ has a uniform Lipschitz bound on every compact subset of $(0,\infty)$. To be precise, choose $L_0>0$ such that $\frac{\alpha}{\sqrt{H_0}}-\frac{\lambda_\pm}{C_j}\geq\frac{L_0}{2}$ for sufficiently large $j$. Hence
	$$\epsilon:=\left\Vert \frac{\tilde{u}_j(rx)}{r} - P_j \right\Vert_{L^\infty(B_1)} \leq \min\left\{ \epsilon_2,\frac{L_0}{2\bar{M}} \right\}$$
	with $\epsilon_2,\bar{M}$ as in Lemma \ref{lem2}. For $y\in\partial\{\tilde{u}_j>0\}\cap\partial\{\tilde{u}_j<0\}\cap B_{r/4}$, the identity $\tilde{u}_j(y)=0$ implies $|y\cdot\nu|\leq Cr\epsilon$. Hence
	$$\left\Vert \frac{\tilde{u}_j(y+rx/2)}{r/2} - P_j \right\Vert_{L^\infty(B_1)} \leq C\epsilon.$$
	By \eqref{e08}-\eqref{e09}, either slope of $\alpha/\sqrt{H_0}, \beta_j$ vary by $C\epsilon\Sigma_{k\geq0}\rho^{k\eta}$. Since both initial slopes lie in a compact subinterval of $(L_0,L_1)$ and $\frac{\lambda_+}{C_j}\to0$, we may take $\epsilon$ small and $j$ large, and iterate Lemma \ref{lem2} at $y$ as in \cite{BF24}, Lemma 5.1, to obtain
	$$\sup_{B_s(y)}|\tilde{u}_j|\leq Cs, \quad 0<s\leq r/2$$
	uniformly in $y$ and $j$. For $x\in B_{r/16}$, let $d=|x-y|=dist(x,\partial\{\tilde{u}_j^\pm>0\})$ for $y\in\partial\{\tilde{u}_j^\pm>0\}$. If $y$ is a two-phase point, the preceding growth estimate gives $|\tilde{u}_j(x)|\leq Cd$. If $y$ is a one-phase point, the Harnack's inequality and comparison with the radial subsolution $c|\tilde{u}_j^\pm|\log(d/|z-x|)$ on $B_d(x)\backslash B_{d/2}(x)$ give $\frac{c|\tilde{u}_j^\pm|}{d}\leq\frac{\lambda_\pm}{C_j}$ by Lemma \ref{vis}. In either case, the interior gradient and Harnack's inequality yield $|\nabla\tilde{u}_j^\pm|\leq C$ in $B_{r/16}$ uniformly in $j$. Scaling back and take $\delta\leq r/16$, we obtain
	$$\Vert \nabla u_j \Vert_{L^\infty(B_{\delta})} \leq CC_j.$$
	Thus $u_j$ satisfies (i), a contradiction.
\end{proof}

This result implies the Lipschitz continuity of the minimizer $u$ of the quasilinear-linear two-phase functional $\mathcal{J}(u)$.

\begin{lem} \label{lip}
	Suppose $u$ is a minimizer of $\mathcal{J}(u)$ in $D$. Then $u\in C_{loc}^{0,1}(D)$.
\end{lem}

\begin{proof}
	We only focus on the points near $\Gamma_{\rm tp}$, since the interior gradient bound follows from the classical elliptic theory \cite{GT01}, and the proof for points on $\Gamma_{\rm op}^\pm$ is given by one-phase works \cite{AC81,ACF84-2,V23}.
	
	Let $\delta, L$ and $C$ be the constants in Lemma \ref{dichotomy1}. Assume $0\in\Gamma_{\rm tp}$ and denote $\tilde{L}:=\max\{ \Vert u \Vert_{L^\infty(B_1)}, L \}$. Then either
	$$|\nabla u|\leq C\tilde{L} \quad \text{in} \quad B_\delta,$$
	or
	$$\frac{1}{\delta}\Vert u \Vert_{L^\infty(B_\delta)}\leq\frac12\tilde{L}.$$
	We claim that there is $C\geq1$ such that
	\begin{equation} \label{e05}
	\Vert u \Vert_{L^\infty(B_{\delta^k})}\leq C\tilde{L}\delta^k \quad \text{for any $k\geq0$}.
	\end{equation}
	Indeed, define
	$$u_{\delta^k}(x):=\frac{u(\delta^k x)}{\delta^k} \quad \text{and} \quad M_k:=\Vert u_{\delta^k} \Vert_{L^\infty(B_1)}.$$
	
	If \eqref{e07} holds at every scale, Then $M_{k+1}\leq\frac12\max\{M_k,L\}\leq\frac12\tilde{L}$. Induction gives $M_k\leq\tilde{L}$ for any $k\geq0$, thus proving \eqref{e05}.
	
	Otherwise, let $k_0\geq0$ be the first index for which \eqref{e07} fails for $u_{\delta^{k_0}}$. Then \eqref{e06} holds for $u_{\delta^{k_0}}$ and hence
	$$\Vert \nabla u_{\delta^{k_0}} \Vert_{L^\infty(B_{\delta})} \leq C\tilde{L}.$$
	Since $u_{\delta^{k_0}}(0)=0$, for every integer $k\geq k_0+1$ we obtain
	$$\Vert u \Vert_{L^\infty(B_{\delta^k})}=\delta^{k_0}\Vert u_{\delta^{k_0}} \Vert_{L^\infty(B_{\delta^{k-k_0}})}\leq C\tilde{L}\delta^k.$$
	This proves \eqref{e05} for all integers $k\geq0$.
	
	Now for any fixed $r$, choose $k$ satisfying $\delta^{k+1}<r\leq\delta^k$. From \eqref{e05} we obtain
	$$\Vert u \Vert_{L^\infty(B_r)}\leq\Vert u \Vert_{L^\infty(B_{\delta^k})}\leq C\tilde{L}\delta^k\leq\frac{C\tilde{L}}{\delta}r.$$
	By translation and scaling, the estimate holds uniformly at two-phase points on compact subset of $D$. The same argument as in Lemma \ref{dichotomy1}, now with parameters $\lambda_\pm$, gives the local bound of $|\nabla u|$ near $\Gamma_{\rm tp}$. Together with the one-phase gradient estimate \cite{ACF84-2}, this yields $u\in C_{loc}^{0,1}(D)$.
\end{proof}

\section{The classification of the blow-up limit and the regularity of the free boundary} \label{s4}

\subsection{Blow-up analysis}  \label{s4-1}

In this section we classify the blow-up limits of $u$ at every two-phase point $x_0\in\Gamma_{\rm tp}$. As stated in Section \ref{s1-3}, the standard implementation of the Weiss monotonicity formula does not work. Instead, we do not require a priori homogeneity result and use the compactness result in Section \ref{s2-4} that each blow-up limit is a global minimizer of $\mathcal{J}$ in $\mathbb{R}^2$.

Following the variational method of Savin and Valdinoci \cite{SV13}, we first show a comparison property for translation of global minimizers.

\begin{lem} \label{lem5}
	Suppose $U$ is a global Lipschitz minimizer of $\mathcal J$ in $\mathbb R^2$. Then for every $h\in\mathbb R^2$, the functions
	$$\min\{U(x),U(x-h)\} \qquad\text{and}\qquad \max\{U(x),U(x-h)\}$$
	are global minimizers of $\mathcal J$ in $\mathbb R^2$.
\end{lem}

\begin{proof}
	Fix $h\in\mathbb R^2$. For $R>1$, let
	\begin{equation*}
	\eta_R(x)=
	\begin{cases}
	1, & |x|\leq\sqrt{R},\\
	\frac{2\log(R/|x|)}{\log R}, & \sqrt{R}<|x|<R,\\
	0, & |x|\geq R.
	\end{cases}
	\end{equation*}
	Direct calculation gives
	$$\|\nabla\eta_R\|_{L^\infty(\mathbb R^2)} \leq\frac{2}{\sqrt{R}\log R}, \qquad \int_{B_R}|\nabla\eta_R|^2 dx=\frac{4\pi}{\log R}.$$
	For $|t|\leq1$, set $T_t(x)=x+t\eta_R(x)h$. Choose $R$ sufficiently large such that $|h|\|\nabla\eta_R\|_{L^\infty}\leq1/2$. Then $T_t$ is a bijection mapping $B_R$ onto $B_R$, and agrees with the identity map on $\partial B_R$.
	
	We claim that for $U_t=U\circ T_t^{-1}$, we have
	\begin{equation} \label{e17}
	0\leq\mathcal J(U_1;B_R)-\mathcal J(U;B_R)
	\leq\frac{C|h|^2}{\log R}.
	\end{equation}
	Indeed, changing variables by $y=T_t(x)$, the corresponding energy functional writes
	$$\int_{B_R} \left[ F\left(\left|DT_t^{-T}\nabla U^+\right|^2\right) + \left|DT_t^{-T}\nabla U^-\right|^2 +G(\lambda_+^2)\chi_{\{U>0\}}+\lambda_-^2\chi_{\{U<0\}} \right]\det DT_t dx$$
	with $\det DT_t=1+th\cdot\nabla\eta_R$. To estimate the gradient terms, we observe that for $|t|\leq1$,
	$$\|DT_t^{-1}\|\leq2, \qquad \|\partial_t DT_t^{-1}\|\leq C|h||\nabla\eta_R|, \qquad \|\partial_t^2 DT_t^{-1}\|\leq C|h|^2|\nabla\eta_R|^2.$$
	Hence
	$$\mathcal J(U_1;B_R)+\mathcal J(U_{-1};B_R)-2\mathcal J(U;B_R)\leq C|h|^2\int_{B_R}|\nabla\eta_R|^2 dx,$$
	with $U_{\pm1}=U$ on $\partial B_R$. The minimality of $U$ therefore gives \eqref{e17}.
	
	Set $w_R=\min\{U,U_1\}$ and $W_R=\max\{U,U_1\}$. Since $\nabla U=\nabla U_1$ almost everywhere on $\{U=U_1\}$,
	$$\mathcal J(w_R;B_R)+\mathcal J(W_R;B_R)=\mathcal J(U;B_R)+\mathcal J(U_1;B_R).$$
	Both $w_R$ and $W_R$ are equal to $U$ on $\partial B_R$. Hence
	$$0\leq\mathcal J(w_R;B_R)-\mathcal J(U;B_R)\leq\frac{C|h|^2}{\log R},$$
	and the same inequalities hold for $W_R$.
	
	Now let $B$ be a fixed ball and put $w=\min\{U(x),U(x-h)\}$. For sufficiently large $R$, we have $w_R=w$ in a neighborhood of $\overline B$, since $T_1(x)=x+h$ on $B_{\sqrt R}$. If $v-w\in W^{1,2}_0(B)$, replacing $w_R$ by $v$ in $B$ gives an admissible competitor for $U$ in $B_R$. Consequently,
	$$\mathcal J(w;B)-\mathcal J(v;B)\leq\mathcal J(w_R;B_R)-\mathcal J(U;B_R)\leq\frac{C|h|^2}{\log R}.$$
	Letting $R\to\infty$ proves that $w$ minimizes $\mathcal J$ in $B$. Applying the same argument to $W_R$ proves the assertion for $\max\{U(x),U(x-h)\}$.
\end{proof}

Lemma \ref{lem5} implies the following result that each connected component of either phase is a half-plane, on which the global minimizer is affine.

\begin{lem} \label{lem6}
	Suppose $U$ is a global Lipschitz minimizer of $\mathcal J$ in $\mathbb R^2$ with $U(0)=0$. Let $D$ be a connected component of $\{U>0\}$ or $\{U<0\}$. Then $D$ is a half-plane and $U$ is affine in $D$.
\end{lem}

\begin{proof}
	We first show that, for every $e\in\partial B_1$, $\partial_e U$ cannot take both positive and negative values in $D$. Suppose that there exist $x_1,x_2\in D$ such that
	$$\partial_e U(x_1)>0>\partial_e U(x_2).$$
	Choose a bounded connected open set $O\Subset D$ containing $x_1$ and $x_2$. By interior differentiability, for all sufficiently small $t>0$ we have $O+te\subset D$ and
	$$U(x_1+te)>U(x_1),\qquad U(x_2+te)<U(x_2).$$
	By Lemma \ref{lem5}, $w(x)=\min\{U(x),U(x+te)\}$ is a minimizer of $\mathcal{J}$. Therefore, both $U$ and $w$ have the strict sign and solve the same phase equation in $O$. Moreover, $U-w\geq0$ in $O$ and $(U-w)(x_1)=0$. The strong minimum principle gives that $U=w$ in $O$, whereas $(U-w)(x_2)>0$. This proves that $\partial_e U$ cannot change sign in $D$ for any $e$.
	
	We may therefore choose $x_*\in D$ satisfying $\nabla U(x_*)\neq0$. Otherwise if $\nabla U(x)\equiv0$, then $U(0)=0$ implies a trivial minimizer. Set $\nu=\nabla U(x_*)/|\nabla U(x_*)|$. If $\nabla U(x)$ lay outside the ray $\{a\nu:a\geq0\}$ at some $x\in D$, then there exists $e\in\partial B_1$ such that
	$$e\cdot\nabla U(x_*)>0>e\cdot\nabla U(x),$$
	which is impossible. Hence $\nabla U(x)\in\{a\nu:a\geq0\}$ throughout $D$.
	
	In each rectangle compactly contained in $D$ with a side parallel to $\nu$, we have $U(x)=f(x\cdot\nu)$ there. The phase equation reduces in the distributional sense to
	$$\bigl(2H(|f'|^2)f'\bigr)'=0\quad\text{if }D\subset\{U>0\},\qquad f''=0 \quad\text{if }D\subset\{U<0\}.$$
	By ellipticity, $a\mapsto 2H(a^2)a$ is strictly increasing. Thus $f'$ is constant in either case. It follows that $\nabla U$ is locally constant in $D$ and hence constant throughout $D$.
	
	Write $U=\ell$ in $D$ for the nonconstant affine function $\ell$. If $D\subset\{U>0\}$, then $D\subset\{\ell>0\}$ and, by continuity, $\partial D\subset\{\ell=0\}$. Hence $D$ is open and relatively closed in the connected half-plane $\{\ell>0\}$, which gives $D=\{\ell>0\}$. The same argument gives $D=\{\ell<0\}$ when $D\subset\{U<0\}$.
\end{proof}

With Lemma \ref{lem6}, we can now state the explicit form of blow-up limits, which plays an important role in the regularity argument of the free boundary.

\begin{prop} \label{prop4}
	Let $u$ be a minimizer of $\mathcal{J}$ in $D$ and $x_0\in\Gamma_{\rm tp}$. Let $u_0$ be a blow-up limit of $u$ at $x_0$. Then $u_0$ is a two-plane solution. More precisely, there exist $\nu\in\partial B_1$ and $\alpha\geq\lambda_+,\beta\geq\lambda_-$
	such that
	$$u_0(x)=\alpha(x\cdot\nu)^+-\beta(x\cdot\nu)^- \quad\text{in} \quad \mathbb{R}^2$$
	with $G(\alpha^2)-\beta^2=G(\lambda_+^2)-\lambda_-^2$.
\end{prop}

\begin{proof}
	Consider the blow-up sequence
	$$\frac{u(x_0+r_kx)}{r_k}\longrightarrow u_0(x), \quad r_k\to0+$$
	strongly in $W_{loc}^{1,2}(\mathbb{R}^2)$ and locally uniformly in $\mathbb{R}^2$. Then $u_0$ is a global Lipschitz minimizer of $\mathcal{J}$ in $\mathbb R^2$. Since $u_0(0)=0$, from the non-degeneracy of $u$ we obtain that $0\in\partial\{u_0>0\}\cap\partial\{u_0<0\}$ is a two-phase free boundary point.
	
	By Lemma \ref{lem6}, every component of either phase is a half-plane. Thus for some $\nu\in\partial B_1$ and $b\leq a$, the positive component $O_1=\{x\cdot\nu>a\}\subset\{u_0>0\}$ and the negative component $O_2=\{x\cdot\nu<b\}\subset\{u_0<0\}$. Since $0$ is a two-phase free boundary point, we have $a=b=0$ and
	$$\{x\cdot\nu>0\}=\{u_0>0\}, \quad \{x\cdot\nu<0\}=\{u_0<0\}.$$ 
	The affine representation in Lemma \ref{lem6} now gives
	$$u_0(x)=\alpha(x\cdot\nu)^+-\beta(x\cdot\nu)^-$$
	for some $\alpha,\beta>0$. Similar arguments as in Proposition \ref{prop1} and Lemma \ref{lem7} imply that $G(\alpha^2)-\beta^2=G(\lambda_+^2)-\lambda_-^2$ and $\alpha\geq\lambda_+, \beta\geq\lambda_-$ for the global minimizer $u_0$.
\end{proof}

\subsection{Regularity of the free boundary} \label{s4-2}

The main underlying idea of attacking the free boundary regularity is to set up an iterative improvement of flatness at the free boundary point, namely, the rule of ``flatness implies $C^{1,\gamma}$". In the 1980s, Caffarelli developed a classical strategy based on Harnack principles and families of continuous perturbations (\cite{C87,C88,C89}). More recently, De Silva  \cite{DS11} introduced a new approach for non-homogeneous one-phase models without branch points, relying on partial Harnack inequalities and linearization techniques. In 2021, De Philippis, Spolaor and Velichkov refined the discussion by considering branch points innovatively. The method is very well adapted to linear elliptic two-phase problems \cite{DSFS14,DSFS16}, $p$-Laplacian problems \cite{BF24,FL24} and nonlinear problems \cite{DSFS15}.

The standard argument for the rule ``flatness implies $C^{1,\gamma}$" will be postponed to Section \ref{s5}, and the proof of the regularity of the free boundary is presented here.

\begin{proof}[Proof of Theorem B]
	For any fixed $x_*\in\Gamma_{\rm tp}$, we prove that there exists $r_0>0$ with $B_{r_0}(x_*)\Subset D$ such that $\partial\{u>0\}\cap B_{r_0}(x_*)$ and $\partial\{u<0\}\cap B_{r_0}(x_*)$ are $C^{1,\gamma}$ for some $0<\gamma<1$. Without loss of generality assume $x_*=0$.
	
	\emph{Step 1.} We show that for any $x_0,y_0\in\Gamma_{\rm tp}\cap B_{r_0}(0)$,
	$$|\alpha(x_0)-\alpha(y_0)|\leq C|x_0-y_0|^\gamma \quad \text{and} \quad |\nu(x_0)-\nu(y_0)|\leq C|x_0-y_0|^\gamma$$
	for $0<\gamma<1$ and $C>0$.
	
	By Proposition \ref{prop4}, there exist $R>0$ with $B_{2R}\Subset D$, and a two-plane solution $H_{\alpha,\nu}$ such that
	$$\left\Vert \frac{u(Rx)}{R} - H_{\alpha,\nu} \right\Vert_{L^\infty(B_1)} \leq \frac{\epsilon_0}{2}.$$
	Let $L$ be a Lipschitz bound for $u$ in $B_{2R}$. Choose $r_0<\frac{R}{2}$ satisfying $\frac{Lr_0}{R}\leq\frac{\epsilon_0}{2}$. Then for every $y\in\Gamma_{\rm tp}\cap B_{r_0}$,
	$$\left\Vert \frac{u(y+Rx)}{R} - H_{\alpha,\nu} \right\Vert_{L^\infty(B_1)} \leq \frac{L|y|}{R}+\frac{\epsilon_0}{2}\leq\epsilon_0.$$
	Iterating Theorem \ref{rule} at each $y$ gives a unique blow-up $H_{\alpha(y),\nu(y)}$, with
	$$\left\Vert \frac{u(rx)}{r} - H_{\alpha(y),\nu(y)} \right\Vert_{L^\infty(B_1)} \leq C\left( \frac{r}{R} \right)^\eta \quad \text{for} \quad 0<r\leq R$$
	uniformly in $y$.
	
	Now take $x_0,y_0\in\Gamma_{\rm tp}\cap B_{r_0}$ and set $d=|x_0-y_0|$. Applying the preceding estimate at $x_0,y_0$ and utilizing the Lipschitz continuity of $u$, we obtain
	$$\left\Vert H_{\alpha(x_0),\nu(x_0)} - H_{\alpha(y_0),\nu(y_0)} \right\Vert_{L^\infty(B_1)} \leq 2\left( \frac{r}{R} \right)^\eta + \frac{Ld}{r}.$$
	Taking $r=R(d/R)^{\frac{1}{1+\eta}}$, then we have
	$$|\alpha(x_0)\nu(x_0) - \alpha(y_0)\nu(y_0)|\leq Cd^\gamma$$
	for $\gamma=\frac{\eta}{1+\eta}$. Noticing that 
	$$|\alpha(x_0)\nu(x_0) - \alpha(y_0)\nu(y_0)|^2 = (\alpha(x_0)-\alpha(y_0))^2 + \alpha(x_0)\alpha(y_0)|\nu(x_0)-\nu(y_0)|^2,$$
	it leads to
	$$|\alpha(x_0)-\alpha(y_0)|\leq C|x_0-y_0|^\gamma$$
	and
	$$|\nu(x_0)-\nu(y_0)|\leq C|x_0-y_0|^\gamma.$$
	Similarly,
	$$|\beta(x_0)-\beta(y_0)|\leq C|x_0-y_0|^\gamma.$$
	
	\emph{Step 2.} We show that there exist $C^{0,\gamma}$ functions $\alpha:\partial\{u>0\}\to\mathbb{R}$, $\beta:\partial\{u<0\}\to\mathbb{R}$ satisfying $\alpha\geq\lambda_+$, $\beta\geq\lambda_-$, such that $u^\pm$ are viscosity solutions of
	\begin{equation*}
	\begin{cases}
	div \left( \frac{1}{\rho(|\nabla u^+|^2)}\nabla u^+ \right) = 0 & \text{in} \quad \{u>0\}\cap B_{r_0}(x_0), \\
	|\nabla u^+| = \alpha & \text{on} \quad \partial\{u>0\}\cap B_{r_0}(x_0),
	\end{cases}
	\end{equation*}
	and
	\begin{equation*}
	\begin{cases}
	\Delta u^- = 0 & \text{in} \quad \{u<0\}\cap B_{r_0}(x_0), \\
	|\nabla u^-| = \beta & \text{on} \quad \partial\{u<0\}\cap B_{r_0}(x_0).
	\end{cases}
	\end{equation*}
	
	We only consider the case of $u^+$; the proof for $u^-$ is similar. The governing equation is clearly satisfied, and it remains to verify the free boundary condition. We can deduce from Theorem \ref{rule} that for $x_0\in\Gamma_{\rm tp}$,
	$$\left\Vert \frac{u(x_0+rx)}{r} - H_{\alpha(x_0),\nu(x_0)} \right\Vert_{L^\infty(B_1)}\leq Cr^\eta$$
	for some $C>0$, and hence
	$$|u^+(x)-\alpha(x_0)((x-x_0)\cdot\nu(x_0))^+|\leq C|x-x_0|^{1+\eta} \quad \text{in} \quad B_r(x_0)\cap\{u>0\}.$$
	This implies $|\nabla u^+(x_0)|=\alpha(x_0)$ at $x_0$ in the viscosity sense. If $x_0\in\Gamma_{\rm op}^+$, then $|\nabla u^+(x_0)|=\lambda_+$ follows from Lemma \ref{vis}.
	
	It remains to establish the H\"older continuity of $\alpha$ on $\partial\{u>0\}$. Let $x_0\in\Gamma_{\rm op}^+$ and choose $y_0\in\Gamma_{\rm tp}$ such that $r:=|x_0-y_0|=dist\left( x_0,\Gamma_{\rm tp} \right)$. Up to a rotation we may assume that $\nu(y_0)=e_2=(0,1)$. Since $u(x_0)=0$, we know that
	\begin{align*}
	&\quad \min\{\alpha(y_0),\beta(y_0)\}|(x_0-y_0)\cdot e_2| \\
	&\leq|\alpha(y_0)\left( (x_0-y_0)\cdot e_2 \right)^+ - \beta(y_0)\left( (x_0-y_0)\cdot e_2 \right)^-| \\
	&\leq Cr^{1+\eta}.
	\end{align*}
	Hence $|(x_0-y_0)\cdot e_2|\leq Cr^{1+\eta}$. Applying the same property in $B_{2r}(y_0)\supset B_r(x_0)$, we obtain for $v(x)=\frac{u^+(x_0+rx)}{r}$,
	$$\alpha(y_0)(x_2-\delta)^+\leq v(x) \leq \alpha(y_0)(x_2+\delta)^+ \quad \text{in} \quad B_1$$
	with $\delta=Cr^\eta$.
	
	We claim that $\alpha(y_0)-\lambda_+\leq C\delta$. To this end, consider
	$$P(x)=Kx_2^2-x_1^2-Kx_2 \quad \text{and} \quad w_t(x)=\alpha(y_0)(x_2+C_0\delta P(x)+t\delta)^+.$$
	By uniform ellipticity, $w_t$ is a strict subsolution in its positive phase with $K$ sufficiently large. Since $P\leq-\frac14$ on $\partial B_{1/2}\cap\{x_2\geq0\}$, choosing $C_0$ sufficiently large and $\delta$ sufficiently small, the standard sliding argument yields a contact point from below on $\partial\{v>0\}\cap B_{1/2}$. The one-phase viscosity boundary condition then gives
	$$\alpha(y_0)(1-C\delta)\leq|\nabla w_t^+|\leq\lambda_+.$$
	Hence $0\leq\alpha(y_0)-\lambda_+\leq C\delta$. Combining this estimate with Step 1, for every $y\in\Gamma_{\rm tp}$ sufficiently close to $x_0$, we obtain
	$$|\alpha(x_0)-\alpha(y)|\leq|\lambda_+-\alpha(y_0)|+|\alpha(y_0)-\alpha(y)|\leq C|x_0-y|^{\gamma}.$$
	This proves the desired H\"older continuity of $\alpha$ on $\partial\{u>0\}$. The argument for $\beta$ is analogous.
	
	\emph{Step 3.} We prove that the free boundaries $\partial\{u>0\}$ and $\partial\{u<0\}$ are $C^{1,\gamma}$ in $B_{r_0}$, respectively.
	
	We can deduce from the quasilinear one-phase work \cite{BLO20}, replacing its $g(s)$ in Theorem 1.3 with $sH(s^2)$, to get that $\partial\{u>0\}\in C^{1,\gamma}(B_{r_0})$. More precisely, for $\frac{u^+(x_0+rx)}{r\alpha(x_0)}$, set $g_a(t)=tH(a^2t^2)$ with $a=\alpha(x_0)$. By \eqref{cond},
	$$H_mt\leq g_a(t) \leq H_M t \quad \text{and} \quad 1\leq\frac{tg_a'(t)}{g_a(t)}=1+\frac{2a^2t^2H'(a^2t^2)}{H(a^2t^2)}\leq1+\frac{2H_M}{H_m}.$$
	By Step 2, $u^+$ is a viscosity solution of the one-phase problem with H\"older boundary function $\alpha(x)>0$ near $x_0$. Then Step 1 yields
	$$(x\cdot\nu(x_0)-\delta_r)^+\leq\frac{u^+(x_0+rx)}{r\alpha(x_0)}\leq(x\cdot\nu(x_0)+\delta_r)^+ \quad \text{in} \quad B_1$$
	with $\delta_r=Cr^\eta\to0$ as $r\to0$. Furthermore, extend $\alpha$ locally as a positive H\"older function in $B_1$, we have
	$$\left\Vert \frac{\alpha(x_0+rx)}{\alpha(x_0)}-1 \right\Vert_{C^{0,\gamma}(B_1)} \leq Cr^\gamma.$$
	Thus, the required flatness condition is satisfied at sufficiently small scales.
	
	For $\partial\{u<0\}$, this follows directly from the one-phase results for the Laplacian \cite{DS11}.
\end{proof}

\section{The rule of ``flatness implies $C^{1,\gamma}$"} \label{s5}

In this section, we exhibit the rule of ``flatness implies $C^{1,\gamma}$", which is also known as \emph{$\epsilon$-regularity} or \emph{flatness decay}. Intuitively, the rule indicates that if a solution $u$ is sufficiently close to a two-plane solution $H_{\alpha,\nu}$ whose free boundary is flat, then $u$ is much closer to another $H_{\alpha_*,\nu_*}$ in a smaller scale; thus the $C^{1,\gamma}$ regularity of the free boundary follows by iteration.

\begin{thm} \label{rule}
	Suppose $u$ is the minimizer of $\mathcal{J}$ in $B_1$ and $0\in\Gamma_{\rm tp}$. Then for every $L_0,L_1>0$ and $0<\eta<\frac12$, there exist constants $\epsilon_0>0,C>0$ and $0<\rho<1$ depending on $H_m,H_M,L_0,L_1,\lambda_\pm,\eta$ such that if
	$$\Vert u-H_{\alpha,\nu} \Vert_{L^\infty(B_1)} \leq \epsilon_0 \quad \text{for some} \quad \max\{\lambda_+,L_0\}\leq\alpha\leq L_1,$$
	then there exist $\nu_*\in\partial B_1$ and $\alpha_*\geq\max\{\lambda_+,L_0/2\}$ such that
	\begin{equation} \label{e08}
	|\nu-\nu_*|+|\alpha-\alpha_*|\leq C \Vert u-H_{\alpha,\nu} \Vert_{L^\infty(B_1)}
	\end{equation}
	and
	\begin{equation} \label{e09}
	\Vert u_\rho-H_{\alpha_*,\nu_*} \Vert_{L^\infty(B_1)}\leq\rho^\eta\Vert u-H_{\alpha,\nu} \Vert_{L^\infty(B_1)},
	\end{equation}
	where $u_\rho(x)=\frac{u(\rho x)}{\rho}$.
\end{thm}

As in \cite{BF24,DPSV21}, Theorem \ref{rule} follows directly from the two upcoming lemmas, which are distinguished according to whether the two-phase point is a branch point or not.

\begin{lem}[The rule for branch points] \label{lem1}
	For every $L_0,L_1>0$, $0<\eta<\frac12$ and $M>0$, there exist $\epsilon_1, C_1, \rho$ depending on $H_m,H_M,L_0,L_1,\lambda_\pm,\eta,M$ such that if $u$ is a minimizer of $\mathcal{J}$ in $B_1$, $0\in\Gamma_{\rm tp}$, and furthermore
	$$\Vert u-H_{\alpha,\nu} \Vert_{L^\infty(B_1)} \leq \epsilon_1 \ \text{with} \ \lambda_+\leq\alpha\leq \lambda_+ + M\Vert u-H_{\alpha,\nu} \Vert_{L^\infty(B_1)},$$
	for some $L_0\leq\alpha\leq L_1$, then there exists $\nu_*\in\partial B_1$ and $\alpha_*\geq\lambda_+$ such that \eqref{e08} and \eqref{e09} hold with parameters $C_1$ and $\rho$.
\end{lem}

\begin{lem}[The rule for interior two-phase points] \label{lem2}
	For every $L_0,L_1>0$ and $0<\eta<\frac12$, there exist $\epsilon_2, \bar{M}, C_2, \rho$ depending on $H_m,H_M,L_0,L_1,\eta$ such that if $u$ is a minimizer of $\mathcal{J}$ in $B_1$, $0\in\Gamma_{\rm tp}$, and furthermore
	$$\Vert u-H_{\alpha,\nu} \Vert_{L^\infty(B_1)} \leq \epsilon_2 \quad \text{with} \quad \alpha\geq\lambda_+ + \bar{M}\Vert u-H_{\alpha,\nu} \Vert_{L^\infty(B_1)},$$
	for some $L_0\leq\alpha,\beta\leq L_1$, then there exists $\nu_*\in\partial B_1$ and $\alpha_*\geq\max\{\lambda_+,L_0/2\}$ such that \eqref{e08} and \eqref{e09} hold with parameters $C_2$ and $\rho$.
\end{lem}

To apply Lemma \ref{lem2}, observe that the relation $G(\alpha^2)-\beta^2=G(\lambda_+^2)-\lambda_-^2$ gives $\lambda_-^2\leq\beta^2\leq \lambda_-^2+3H_ML_1^2$, whenever $\lambda_+\leq\alpha\leq L_1$. Thus both slopes are uniformly bounded for fixed $\lambda_\pm$. Fix $\eta<\sigma<1/2$. Apply Lemma \ref{lem2} with exponent $\sigma$, and then Lemma \ref{lem1} with $M=\bar M$ and the same exponent. Let $\rho_1$ and $\rho_2$ be the radii given by Lemmas \ref{lem2} and \ref{lem1}, respectively. Set $r_0=1$, $H_0=H_{\alpha,\nu}$, and $\varepsilon=\|u-H_0\|_{L^\infty(B_1)}$. Iterating the two lemmas according to the slope at each step gives radii $r_{k+1}\in\{\rho_1r_k,\rho_2r_k\}$ and two-planes $H_k=H_{\alpha_k,\nu_k}$ such that $\Vert u_{r_k}-H_k \Vert_{L^\infty(B_1)}\leq r_k^\sigma\varepsilon$. For $r_{k+1}<r\leq r_k$, the homogeneity of $H_k$ gives
$$\Vert u_r-H_k \Vert_{L^\infty(B_1)} \leq \frac{r_k}{r}r_k^\sigma\varepsilon \leq \min\{\rho_1,\rho_2\}^{-(1+\sigma)}r^\sigma\varepsilon.$$
Moreover,
$$|\alpha_k-\alpha|+|\nu_k-\nu| \leq C\varepsilon\sum_{j=0}^{k-1}r_j^\sigma \leq C'\varepsilon,$$
since $r_j\leq\max\{\rho_1,\rho_2\}^j$. Choosing $r=\rho$ so that
$\rho^{\sigma-\eta}\leq\min\{\rho_1,\rho_2\}^{1+\sigma}$ gives \eqref{e08}-\eqref{e09} at a common radius.

\begin{rem} \label{rem2}
	Throughout this section, although the coefficient $H(s)$ is assumed to satisfy \eqref{cond}, only the following weaker assumptions are needed:
	\begin{equation} \label{cond2}
	H_m\leq H(s)\leq H_M, \qquad 0\leq sH'(s)\leq H_M, \qquad s^2|H''(s)|\leq H_M,
	\end{equation}
	with the last inequality understood almost everywhere. For the rescaled problems considered in Section \ref{s3}, we shall also consider the rescaled coefficients
	$$H_c(s)=H(c^2s) \quad \text{for} \quad c>1$$
	together with
	$$F_c(s):=c^{-2}F(c^2s), \qquad G_c(s):=c^{-2}G(c^2s).$$
	These coefficients satisfy \eqref{cond2} for $s>0$, and the estimate in Lemma \ref{lem2} can be established uniformly in $c$ for the coefficients $H_c$ and $\frac{\lambda_\pm}{c}$. In fact, setting $A_c(p)=H_c(|p|^2)p$ for $p\in\mathbb{R}^2$ away from the origin, we have
	$$H_mI\leq DA_c(p)\leq3H_MI, \qquad |D^2A_c(p)|\leq\frac{CH_M}{|p|}, \qquad |G_c''(s)|\leq\frac{5H_M}{s}.$$
	The subsequent arguments rely only on uniform ellipticity, while the linearization and Taylor expansions in Section \ref{s5-2} are performed away from the origin, since the comparison slopes are uniformly bounded away from zero.
\end{rem}

Let $u_k$ be a sequence of minimizers of $\mathcal{J}$ with $0\in\partial\{u_k>0\}\cap\partial\{u_k<0\}$. Throughput this section, we assume that
\begin{equation} \label{e10}
0<\epsilon_k:=\Vert u_k-H_{\alpha_k,\nu} \Vert_{L^\infty(B_1)}\to0 \quad \text{and} \quad \max\{L_0,\lambda_+\}\leq\alpha_k\leq L_1,
\end{equation}
and $\beta_k$ is determined by $G(\alpha_k^2)-\beta_k^2=G(\lambda_+^2)-\lambda_-^2$. The case $\epsilon_k=0$ is trivial. We also set
\begin{equation} \label{e12}
l:=\lim_{k\to\infty}\frac{G(\alpha_k^2)-G(\lambda_+^2)}{2\epsilon_k}=\lim_{k\to\infty}\frac{\beta_k^2-\lambda_-^2}{2\epsilon_k}
\end{equation}
which we assume to exist up to a subsequence. We shall encounter two regimes of $l$ in Lemma \ref{lem1} ($0\leq l<\infty$) from Lemma \ref{lem2} ($l=\infty$), in the contradiction argument respectively.

In order to measure the normalized distance between $u_k$ and $H_{\alpha_k,\nu}$, consider the linearized sequence
\begin{equation} \label{e11}
v_k(x)=
\begin{cases}
v_{+,k}(x)=\frac{u_k(x)-\alpha_k(x\cdot\nu)}{\alpha_k\epsilon_k}, & x\in\overline{\{u_k>0\}}\cap B_1, \\
v_{-,k}(x)=\frac{u_k(x)-\beta_k(x\cdot\nu)}{\beta_k\epsilon_k}, & x\in\overline{\{u_k<0\}}\cap B_1.
\end{cases}
\end{equation}
Notice that for fixed $\lambda_\pm$, the upper and lower bound of $\beta_k$ is determined by the condition $G(\alpha_k^2)-\beta_k^2=G(\lambda_+^2)-\lambda_-^2$. When $\lambda_\pm$ vary, the uniform estimate in Lemma \ref{lem2} is stated for comparison planes whose two slopes belong to a fixed interval $[L_0,L_1]\subset(0,\infty)$. We prove the compactness of $v_k$ through the partial boundary Harnack inequality in Section \ref{s5-1}, and derive the linearized problem in Section \ref{s5-2}.

We give the detailed proof in the regime $l<\infty$. The case $l=\infty$ follows the argument of \cite{BF24,DPSV21}, with the modifications required by the quasilinear equation in the positive phase described below.

\subsection{Partial boundary Harnack inequality} \label{s5-1}

Let's start with an auxiliary function $\phi(x)$ for handling $u_k^+$. Notice that similar arguments apply to $u_k^-$, which is harmonic in $\{u_k<0\}$; see \cite{DPSV21}.

Let $Q=(Q_1,Q_2)=\frac15\nu$ be a point for some fixed $\nu\in\partial B_1$ and define $\phi(x):B_1\to\mathbb{R}$ by
\begin{equation*}
\phi(x)=
\begin{cases}
1, & x\in B_{1/20}(Q), \\
\kappa\left( |x-Q|^{-m} - \left(\frac34\right)^{-m} \right), & x\in B_{3/4}(Q)\backslash\overline{B_{1/20}(Q)}, \\
0, & \text{otherwise.}
\end{cases}
\end{equation*}
with $\kappa=\frac{1}{20^m - (4/3)^m}$ and $m$ to be determined. Then $\phi$ has the following properties:
\begin{enumerate}
	\item $0\leq\phi\leq1$ in $B_1$ and $\phi=0$ on $\partial B_1$.
	\item $D\phi=-\frac{m\kappa(x-Q)}{|x-Q|^{m+2}}$ and $D^2\phi=-\frac{m\kappa I}{|x-Q|^{m+2}} + \frac{m(m+2)\kappa(x-Q)\otimes(x-Q)}{|x-Q|^{m+4}}$ with the unit matrix $I$. Then for any $p\in\mathbb{R}^2$, it holds for sufficiently large $m$ that
	$$H(|p|^2)\Delta\phi + 2H'(|p|^2)D^2\phi p\otimes p \geq \frac{m\kappa}{|x-Q|^{m+2}}\left( (m+2)H_m-6H_M \right)>0$$
	in $\{0<\phi<1\}$, and
	$$\Delta\phi=\frac{\kappa m^2}{|x-Q|^{m+2}}>0$$
	in $\{0<\phi<1\}$.
	\item $\partial_\nu\phi=-\frac{m\kappa}{|x-Q|^{m+2}}\left(x\cdot\nu-\frac15\right)>0$ in $\{0<\phi<1\}\cap\left\{|x\cdot\nu|<\frac15\right\}$.
	\item $\phi\geq c>0$ in $B_{1/6}$ for some universal $c>0$.
\end{enumerate}

The following lemma allows a slight adjustment for the slope of a linear comparison function with $u^+$.

\begin{lem} \label{lem3}
	Let $P=\frac12\nu$, $v:B_1\to\mathbb{R}$ be a continuous function satisfying $div\left( H(|\nabla v|^2)\nabla v \right)=0$ in $\{v>0\}\cap B_1$, and
	$$\lambda(x\cdot\nu+b)^+\leq v \leq \lambda(x\cdot\nu+a)^+$$
	for some $a,b\in\left( -\frac1{10},\frac1{10} \right)$. Then for all $0<\epsilon<\frac12$, there is a universal constant $\tau=\tau(\lambda,H_m,H_M)$ such that,
	$$\text{if} \quad v(P)\leq\lambda(1-\epsilon)\left( \frac12+a \right)^+ \quad \text{then} \quad v(x)\leq\lambda(1-\tau\epsilon)(x\cdot\nu+a)^+ \quad \text{in} \quad B_{1/4},$$
	and
	$$\text{if} \quad v(P)\geq\lambda(1+\epsilon)\left( \frac12+b \right)^+ \quad \text{then} \quad v(x)\geq\lambda(1+\tau\epsilon)(x\cdot\nu+b)^+ \quad \text{in} \quad B_{1/4}.$$
\end{lem}

\begin{proof}
	We prove only the first implication; the second statement can be obtained by similar arguments. Denote $h(x):=\lambda(x\cdot\nu+a)^+$, then $h(P)-v(P)\geq\lambda\epsilon\left(\frac12+a\right)^+\geq\frac25\lambda\epsilon$. Moreover, $v(x)>0$ and $h(x)>0$ in $B_{1/4}(P)$. Since $h-v$ satisfies a linear equation with ellipticity bounds $H_m$ and $3H_M$ in $B_{1/4})(P)$, Harnack's inequality gives that there exists $C_1>0$,
	$$h(x)-v(x)\geq C_1\lambda\epsilon \quad \text{for} \quad x\in B_{1/8}(P).$$
	Hence there exists $C_2=C_2(\lambda,a,C_1)>0$,
	$$v(x)\leq\lambda(x\cdot\nu+a)^+ - \frac25C_1\lambda\epsilon\leq\lambda(1-C_2\epsilon)(x\cdot\nu+a)^+ \quad \text{for} \quad x\in B_{1/8}(P).$$
	Now introduce the function $w(x)$ satisfying
	\begin{equation*}
	\begin{cases}
	div\left( H(|\nabla w|^2)\nabla w \right) = 0 & \text{in} \quad \left( B_1\backslash B_{1/8}(P) \right)\cap\{x\cdot\nu>-a\}, \\
	w=0 & \text{on}  \quad B_1\cap\{x\cdot\nu=-a\}, \\
	w=\lambda(x\cdot\nu+a)^+ & \text{on}  \quad \partial B_1\cap\{x\cdot\nu>-a\}, \\
	w=\lambda(1-C_2\epsilon)(x\cdot\nu+a)^+ & \text{on}  \quad \partial B_{1/8}(P)\cap\{x\cdot\nu>-a\}.
	\end{cases}
	\end{equation*}
	The existence of $w$ follows from \cite{GT01}, Theorem 11.4. Set $Z=\frac{h-w}{\lambda\epsilon}$, which has a strictly positive lower bound on $\partial B_{1/8}$. Since $h$ is affine in the comparison domain, and $Z$ satisfies, in the viscosity sense,
	$$H(|\nabla w|^2)\Delta Z + 2H'(|\nabla w|^2)\nabla w D^2Z \nabla w=0.$$
	By \eqref{cond2}, $Z$ satisfies the Pucci inequalities with ellipticity constants $H_m$ and $3H_M$, uniformly under the rescaling in Remark \ref{rem2}. From \cite{SS14}, Proposition 2.5, the Hopf's boundary lemma shows that there exists $\tau>0$ independent of $\epsilon$ such that
	$$Z(x)\geq\tau(x\cdot\nu+a)^+, \quad x\in B_{1/4}\cap\{x\cdot\nu>-a\}.$$
	Thus from the comparison principle (Theorem 10.1 in \cite{GT01}),
	$$v\leq w\leq \lambda(1-\tau\epsilon)(x\cdot\nu+a)^+ \quad \text{in} \quad B_{1/4}\cap\{x\cdot\nu>-a\}.$$
	This completes the proof. 
\end{proof}

We next prove the partial boundary Harnack inequalities for the branch case. We use the auxiliary function $\phi(x)$ to construct comparison functions.

\begin{lem} \label{pbh}
	Let $\lambda_\pm>0$, suppose $u$ is a minimizer of $\mathcal{J}$ in $B_4$. Then there exist constants $\bar{\epsilon}=\bar{\epsilon}(\lambda_\pm,H_m,H_M)>0$, $\bar{c}=\bar{c}(\lambda_\pm,H_m,H_M)\in(0,1)$ such that the following properties hold true.
	
	If for $a_0,b_0,c_0,d_0\in\left( -\frac{1}{10},\frac{1}{10} \right)$,
	\begin{equation*}
	\begin{cases}
	\lambda_+(x\cdot\nu+b_0)^+ \leq u^+ \leq \lambda_+(x\cdot\nu+a_0)^+ & \text{in} \quad B_4, \\
	-\lambda_-(x\cdot\nu+d_0)^- \leq -u^- \leq -\lambda_-(x\cdot\nu+c_0)^- & \text{in} \quad B_4,
	\end{cases}
	\end{equation*}
	where $b_0\leq a_0, d_0\leq c_0, b_0\leq d_0, a_0\leq c_0$ and $(a_0-b_0)+(c_0-d_0)\leq\bar\epsilon$. Then there exist $a_1,b_1,c_1,d_1\in\left( -\frac{1}{10},\frac{1}{10} \right)$,
	\begin{equation*}
	\begin{cases}
	\lambda_+(x\cdot\nu+b_1)^+ \leq u^+ \leq \lambda_+(x\cdot\nu+a_1)^+ & \text{in} \quad B_{1/6}, \\
	-\lambda_-(x\cdot\nu+d_1)^- \leq -u^- \leq -\lambda_-(x\cdot\nu+c_1)^- & \text{in} \quad B_{1/6},
	\end{cases}
	\end{equation*}
	where $b_1\leq a_1, d_1\leq c_1, b_1\leq d_1, a_1\leq c_1$ and $(a_1-b_1)\leq\bar{c}(a_0-b_0)$, $(c_1-d_1)\leq\bar{c}(c_0-d_0)$.
\end{lem}

\begin{proof}
	We state the proof for $u^+$; a similar argument holds for $u^-$, see \cite{DPSV21}.
	
	We first fix $m$ as in property (2) of $\phi$, and take $\tau$ from Lemma \ref{lem3}. Denote the point $P=2\nu$, we distinguish two cases.
	
	\emph{Case 1. Improvement from below.}
	
	Assume $u^+(P)\geq\lambda_+(2+b_0)^+ + \frac{\lambda_+(a_0-b_0)}{2}$. We aim to show that $u^+(x)\geq\lambda_+(x\cdot\nu+b_1)^+$ in $B_{1/6}$ for some $b_1$.
	
	Let $\epsilon:=a_0-b_0\leq\bar{\epsilon}$. Applying Lemma \ref{lem3} to $\frac{u^+(4x)}{4}$ and decreasing $\tau$ if necessary, we obtain
	$$u^+\geq\lambda_+(1+\tau\epsilon)(s\cdot\nu+b_0)^+ \quad \text{in} \quad B_1$$
	for some $\tau>0$.
	
	\emph{Subcase 1.1. $0\leq d_0-b_0\leq\eta\epsilon$ for some small $\eta>0$.}
	
	In this subcase,
	\begin{align*}
	u(x) & \geq \lambda_+(1+\tau\epsilon)(x\cdot\nu+b_0)^+ - \lambda_-(x\cdot\nu+d_0)^- \\
	&\geq \lambda_+\left(1+\frac{\tau\epsilon}{2}\right)(x\cdot\nu+b_0)^+ - \lambda_-(x\cdot\nu+b_0)^-
	\end{align*}
	since $b_0\leq d_0$. Set for $t\in[0,1]$ that
	$$f_t(x)=\lambda_+\left( 1+\frac{\tau\epsilon}{2} \right)(x\cdot\nu+b_0+ct\epsilon\phi)^+ - \lambda_-(x\cdot\nu+b_0+ct\epsilon\phi)^-,$$
	for sufficiently small $c$. Hence,
	$$u(x)\geq\lambda_+\left( 1+\frac{\tau\epsilon}{2} \right)(x\cdot\nu+b_0+c\epsilon)^+\geq f_t(x) \quad \text{in} \quad B_{1/20}(Q).$$
	Note that $f_0(x)\leq u(x)$ in $B_1$. Let $\bar{t}\in[0,1]$ be the largest $t$ such that $f_t(x)\leq u(x)$ in $B_1$. To ensure that the first contact occurs at $t>0$, we replace $t\phi$ by $t\phi-\delta$ with $\delta\to0+$. For simplicity, we omit this perturbation in the notation.
	
	We claim that $\bar{t}=1$. Otherwise suppose by contradiction that $\bar{t}<1$, and then there exists $\bar{x}\in B_1$ such that $u(x)-f_{\bar{t}}(x)\geq u(\bar{x})-f_{\bar{t}}(\bar{x})=0$ for any $x\in B_1$. By property (2) of $\phi$, we have
	$$div\left( H(|\nabla f_{\bar{t}}|^2)\nabla f_{\bar{t}} \right)>0 \quad \text{in} \quad \{f_{\bar{t}}>0\}\cap\{0<\phi<1\},$$
	and
	$$\Delta f_{\bar{t}}>0 \quad \text{in} \quad \{f_{\bar{t}}<0\}\cap\{0<\phi<1\}$$
	for any $m>\frac{6H_M}{H_m}-2$. Hence $\bar{x}$ is a free boundary point of $u$.
	
	If $\bar{x}\in\Gamma_{\rm op}^+$, then the viscosity boundary condition in Lemma \ref{vis} and the property (3) of $\phi$ indicate
	\begin{align*}
	\lambda_+^2 &\geq |\nabla f_{\bar{t}}(\bar{x})|^2 \\
	&=\lambda_+^2\left( 1+\frac{\tau\epsilon}{2} \right)^2|\nu+c\bar{t}\epsilon\nabla\phi(\bar{x})|^2 \\
	&>\lambda_+^2,
	\end{align*}
	a contradiction. If $\bar{x}\in\Gamma_{\rm tp}$,  by property (3) of $\phi$, we have $1\leq|\nu+c\bar{t}\epsilon\nabla\phi(\bar{x})|^2\leq1+Cc\epsilon$. Then the viscosity boundary condition in Lemma \ref{vis} indicates
	\begin{align*}
	G(\lambda_+^2) - \lambda_-^2 & \geq G(|\nabla f_{\bar{t}}^+(\bar{x})|^2) - |\nabla f_{\bar{t}}^-(\bar{x})|^2 \\
	& \geq G\left( \lambda_+^2\left( 1+\frac{\tau\epsilon}{2} \right)^2|\nu+c\bar{t}\epsilon\nabla\phi(\bar{x})|^2 \right) -\lambda_-^2|\nu+c\bar{t}\epsilon\nabla\phi(\bar{x})|^2 \\
	&>G(\lambda_+^2) - \lambda_-^2 + (H_m\lambda_+^2\tau-Cc\lambda_-^2)\epsilon \\
	&>G(\lambda_+^2) - \lambda_-^2
	\end{align*}
	if we choose sufficiently small $c>0$, and thus leading to a contradiction. On the other hand, $\bar{x}\in\Gamma_{\rm op}$ is excluded by Lemma \ref{vis}. Consequently $\bar{t}=1$, and $u^+\geq f_1$. Denote $\theta:=c\inf_{B_{1/6}}\phi$ and we have
	$$u^+(x)\geq\lambda_+(x\cdot\nu+b_0+\theta\epsilon) \quad \text{in} \quad B_{1/6}.$$
	Setting $a_1=a_0$, $b_1=b_0+\theta\epsilon$. Since $u\geq f_1$ in $B_{1/6}$, which implies that $-u^-\geq-\lambda_-(x\cdot\nu+b_0+\theta\epsilon)^-$, we may replace $d_0$ by $\max\{d_0,b_1\}$ to preserve $b_1\leq d_0$. This completes the subcase with $\bar{c}=1-\theta$.
	
	\emph{Subcase 1.2. $d_0-b_0>\eta\epsilon$ for some small $\eta>0$.}
	
	Consider for $t\in[0,1]$ that
	$$f_t(x)=\lambda_+\left( 1+\frac{\tau\epsilon}{2} \right)(x\cdot\nu+b_0+\eta t\epsilon\phi)^+ - \lambda_-(1-c_1\eta\epsilon)(x\cdot\nu+b_0+\eta t\epsilon\phi)^-.$$
	for some sufficiently small $c_1$. Since $d_0-b_0>\eta\epsilon$, choosing $c_1\leq\frac12$ yields
	$$(1-c_1\eta\epsilon)(x\cdot\nu+b_0)^-\geq(x\cdot\nu+d_0)^- \quad \text{in} \quad B_1.$$
	Hence $u(x)\geq f_0(x)$ in $B_1$. Let $\bar{t}\in[0,1]$ be the largest $t$ such that $f_t(x)\leq u(x)$ in $B_1$. We claim that $\bar{t}=1$. Otherwise suppose by contradiction that $\bar{t}<1$, and then there exists $\bar{x}\in \{0<\phi<1\}\cap B_1$ such that $u(x)-f_{\bar{t}}(x)\geq u(\bar{x})-f_{\bar{t}}(\bar{x})=0$ for any $x\in B_1$. As in Subcase 1.1, the maximum principle implies that $\bar{x}$ is a free boundary point of $u$. Arguing as before, the viscosity conditions lead to a contradiction, hence $\bar{t}=1$. This shows
	$$u^+(x)\geq\lambda_+(x\cdot\nu+b_0+\theta\epsilon)^+ \quad \text{in} \quad B_{1/6}$$
	for some $\theta\in(0,1)$. Decrease $\theta$ such that $\theta<\eta$. Setting $a_1=a_0$, $b_1=b_0+\theta\epsilon\leq d_0$ completes this subcase with $\bar{c}=1-\theta$.
	
	\emph{Case 2. Improvement from above.}
	
	Assume $u^+(P)\leq\lambda_+(2+a_0)^+ - \frac{\lambda_+(a_0-b_0)}{2}$. We aim to prove that $u^+(x)\leq\lambda_+(x\cdot\nu+a_1)^+$ in $B_{1/6}$ for some $a_1$.
	
	Set for $t\in[0,1]$ that
	$$f_t(x)=\lambda_+\left( 1-\frac{\tau\epsilon}{2} \right)(x\cdot\nu+a_0-ct\epsilon\phi)^+$$
	for sufficiently small $c$ satisfying $u(x)\leq\lambda_+(1-\tau\epsilon)(x\cdot\nu+a_0)^+\leq f_0(x)$ in $B_{1/20}(Q)$. By property (2) of $\phi$, $f_t$ is a strict supersolution for $t>0$ in $\{f_t>0\}$. Let $\bar{t}\in[0,1]$ be the largest $t$ such that $u(x)\leq f_t(x)$ in $B_1$. As before, perturb $t\phi$ to $t\phi-\delta$ and take the first contact point as a limit of points where $u>f_t\geq0$. Moreover, at any possible contact point $\bar{x}$ on the free boundary of $u$,
	$$|\nabla f_{\bar{t}}^+(\bar{x})|^2=\lambda_+^2\left( 1-\frac{\tau\epsilon}{2} \right)^2|\nu-c\bar{t}\epsilon\nabla\phi(\bar{x})|^2<\lambda_+^2$$
	for sufficiently small $\epsilon$, contradicting Lemma \ref{vis} at both one-phase and two-phase free boundary points. Analogously as in Case 1, we obtain $\bar{t}=1$, and
	$$u^+(x)\leq\lambda_+(x\cdot\nu+a_0-\theta\epsilon)^+ \quad \text{in} \quad B_{1/6}$$
	for some $\theta\in(0,1)$. Setting $a_1=a_0-\theta\epsilon\leq c_0$, $b_1=b_0$ completes the proof for $u^+$.
	
	Arguing similarly for $u^-$, we obtain the corresponding improvement in $B_{1/6}$. If $c_1<a_0$, the comparison from above also gives $u^+\leq\lambda_+(x\cdot\nu+c_1)^+$ in $B_{1/6}$, so we may take $a_1=c_1$ and $d_1=\max\{d_0,b_1\}$ just as in Subcase 1.1. Intersecting the two bounds obtained for each phase preserves $b_1\leq d_1$ and $a_1\leq c_1$, and gives
	$$a_1-b_1\leq\bar{c}(a_0-b_0), \quad c_1-d_1\leq\bar{c}(c_0-d_0).$$
\end{proof}

For the sake of completeness, we address the partial boundary Harnack inequality for the non-branch case, and give a simple proof.

\begin{lem} \label{pbh2}
	Given $\lambda_+,\lambda_->0$ and $L_0,L_1>0$. Suppose $u$ is a minimizer of $\mathcal{J}$ in $B_4$. Then there exist constants $M>0,\bar{\epsilon}>0,\bar{c}\in(0,1)$ depending on $L_0,L_1,H_m,H_M$ such that the following properties hold true.
	
	If for $a_0,b_0\in\left( -\frac{1}{10},\frac{1}{10} \right)$,
	$$H_{\alpha,\nu}(x+b_0\nu) \leq u(x) \leq H_{\alpha,\nu}(x+a_0\nu) \quad \text{in} \quad B_4$$
	and $L_0\leq\alpha,\beta\leq L_1$ satisfying
	$$\alpha\geq\lambda_+ + M\epsilon,$$
	where $0\leq \epsilon:=a_0-b_0\leq\bar{\epsilon}$. Then there exist $a_1,b_1\in\left( -\frac{1}{10},\frac{1}{10} \right)$,
	$$H_{\alpha,\nu}(x+b_1\nu)\leq u(x) \leq H_{\alpha,\nu}(x+a_1\nu) \quad  \text{in} \quad B_{1/6}$$
	where $0\leq a_1-b_1\leq\bar{c}(a_0-b_0)$.
\end{lem}

\begin{proof}
	The proof follows the argument of \cite{BF24}, Lemma 4.10, or \cite{DPSV21}, Lemma 3.9. We only verify the comparison functions for the present operators.
	
	For the improvement from below, consider
	$$f_t=\alpha\left( 1+\frac{\tau\epsilon}{2} \right)(x\cdot\nu+b_0+ct\epsilon\phi)^+ - \beta(x\cdot\nu+b_0+ct\epsilon\phi)^-.$$
	As in Lemma \ref{pbh}, from property (2) of $\phi$, the possible contact point $\bar{x}$ lies on the free boundary of $u$. At any possible two-phase contact point,
	$$G(|\nabla f_t^+|^2) - |\nabla f_t^-|^2\geq G(\alpha^2)-\beta^2 +(H_m L_0^2\tau-Cc)\epsilon > G(\lambda_+^2)-\lambda_-^2$$
	for sufficiently small $c>0$. Moreover, if $\bar{x}\in\Gamma_{\rm op}^+$, we can deduce that $|\nabla f_t^+(\bar{x})|>\lambda_+$, a contradiction. The case that $\bar{x}\in\Gamma_{\rm op}^-$ is excluded by the presence of $\{f_t>0\}$.
	
	For the improvement from above, consider
	$$f_t=\alpha\left( 1-\frac{\tau\epsilon}{2} \right)(x\cdot\nu+a_0-ct\epsilon\phi)^+ - \beta(x\cdot\nu+a_0-ct\epsilon\phi)^-.$$
	Analogously, $f_t$ is a strict supersolution in both phases and
	$$G(|\nabla f_t^+|^2) - |\nabla f_t^-|^2\leq G(\alpha^2)-\beta^2 - (\frac12 H_m L_0^2\tau-Cc)\epsilon < G(\lambda_+^2)-\lambda_-^2$$
	for sufficiently small $c>0$. This excludes the contact on $\Gamma_{\rm tp}$. Furthermore,
	$$|\nabla f_t^-|^2 - \lambda_-^2 \geq \beta^2-\lambda_-^2-Cc\epsilon\geq(H_mL_0M-Cc)\epsilon>0$$
	for $M$ sufficiently large, excluding the contact on $\Gamma_{\rm op}^-$. The contact on $\Gamma_{\rm op}^+$ is excluded by the presence of $\{f_t<0\}$.
	
	Hence the parameter $C$ only depends on $H_m, H_M, L_0, L_1$ and $\phi$. The conclusion follows as in Lemma \ref{pbh}.
\end{proof}

Now we can derive the compactness of the linearized sequence $v_k$.

\begin{prop} \label{prop2}
	Let $u_k$ be a sequence of minimizers of $\mathcal{J}$ in $B_1$ and $0\in\Gamma_{\rm tp}$. Let $\epsilon_k, \alpha_k$ be as in \eqref{e10}, and let $v_k$ be defined by \eqref{e11}. Then there are H\"older continuous functions
	$$v_\pm: \overline{\{(x\cdot\nu)^\pm>0\}}\cap B_{1/2}\to\mathbb{R}$$
	with $v_+\leq v_-$ on $B_{1/2}\cap\{x\cdot\nu=0\}$ and $v_+(0)=v_-(0)=0$, such that the sequences of the closed graphs
	$$\Gamma_k^\pm:=\left\{ (x,v_{\pm,k}(x)): \ x\in\overline{\{u_k^\pm>0\}\cap B_{1/2}} \right\}$$
	converge, up to a subsequence, in the Hausdorff distance to the closed graphs
	$$\Gamma_\pm:=\left\{ (x,v_\pm(x)): \ x\in\overline{\{(x\cdot\nu)^\pm>0\}\cap B_{1/2}} \right\}.$$
	Furthermore, the following claims hold.
	\begin{enumerate}
		\item (Uniform convergence) For every $\delta>0$, $v_{\pm,k}$ converges uniformly to $v_\pm$ in $\{(x\cdot\nu)^\pm>\delta\}\cap B_{1/2}$.
		\item (Pointwise convergence) For every sequence $x_k\in\overline{\{u_k^\pm>0\}}\cap B_1$ converging to $x\in\overline{\{(x\cdot\nu)^\pm>0\}\cap B_{1/2}}$, we have
		$$v_\pm(x)=\lim_{k\to\infty}v_{\pm,k}(x_k).$$
		In particular, for $x\in\overline{\{(x\cdot\nu)^\pm>0\}\cap B_{1/2}}$, we have
		$$v_\pm(x)=-\lim_{k\to\infty}\frac{x_k\cdot\nu}{\epsilon_k}$$
		for $x_k\in\partial\{u_k^\pm>0\}$ and $x_k\to x$.
	\end{enumerate}
\end{prop}

\begin{proof}
	We prove the branch case $0\leq l<\infty$.
	
	By the triangle inequality, we have
	$$\Vert u_k - H_{\lambda_+,\nu} \Vert_{L^\infty(B_1)}\leq(2(l+1)\max\{(G'(\lambda_+^2)\lambda_+)^{-1},\lambda_-^{-1}\}+1)\epsilon_k$$
	where $l$ is defined as in \eqref{e12} and $k$ is sufficiently large. Note that $G'(\lambda_+^2)=H(\lambda_+^2)+2\lambda_+^2H'(\lambda_+^2)$ is bounded due to the condition \eqref{cond}.
	
	Define
	\begin{equation*}
	w_k:=
	\begin{cases}
	w_{+,k}(x)=\frac{u_k(x)-\lambda_+(x\cdot\nu)}{\alpha_k\epsilon_k}, & x\in\overline{\{u_k>0\}}\cap B_1, \\
	w_{-,k}(x)=\frac{u_k(x)-\lambda_-(x\cdot\nu)}{\beta_k\epsilon_k}, & x\in\overline{\{u_k<0\}}\cap B_1.
	\end{cases}
	\end{equation*}
	Set $r_j=\frac14 24^{-j}$ for any fixed $j\geq0$. Apply Lemma \ref{pbh} repeatedly, then for all sufficiently large $k$, there exists $\bar{c}\in(0,1)$ such that
	$$\limsup_{k\to\infty} osc_{B_{r_j}(z)\cap\overline{\{u_k^\pm>0\}}}w_{\pm,k}\leq C\bar{c}^j$$
	for $z\in B_{1/2}\cap\{x\cdot\nu=0\}$. Letting first $k\to\infty$ and then $j\to\infty$. This implies the Hausdorff convergence of the graphs
	$$\tilde{\Gamma}_k^\pm:=\left\{ (x,w_{\pm,k}(x)): \ x\in\overline{\{u_k^\pm>0\}\cap B_{1/2}} \right\},$$
	up to a subsequence, to
	$$\tilde{\Gamma}_\pm:=\left\{ (x,w_\pm(x)): \ x\in\overline{\{(x\cdot\nu)^\pm>0\}\cap B_{1/2}} \right\},$$
	where $w_\pm$ are H\"older continuous functions. This yields the asserted compactness of the closed graphs $\Gamma_k^\pm$ to $\Gamma_\pm$; see \cite{DSFS14}, Corollary 4.2 or \cite{V23}, Theorem 7.14 and Lemma 7.15 for more details.
	
	Noticing that
	$$v_{+,k}=w_{+,k}-\frac{(\alpha_k-\lambda_+)(x\cdot\nu)}{\alpha_k\epsilon_k}, \quad v_{-,k}=w_{-,k}-\frac{(\beta_k-\lambda_-)(x\cdot\nu)}{\beta_k\epsilon_k},$$
	with converging coefficients $\frac{\alpha-\lambda_+}{\alpha_k\epsilon_k}$ and $\frac{\beta_k-\lambda_-}{\beta_k\epsilon_k}$, statements (1) and (2) follow immediately. In particular, if $x_k^\pm\in\partial\{u_k^\pm>0\}$ and $x_k^\pm\to x\in\{x\cdot\nu=0\}\cap B_{1/2}$, then
	$$v_\pm(x)=-\lim_{k\to\infty}\frac{x_k^\pm\cdot\nu}{\epsilon_k}.$$
	Finally, fix such a point $x$. Then there exists $t_k^-\leq t_k^+$ such that $x+t_k^\pm\nu\in\partial\{u_k^\pm>0\}$. Hence
	$$v_+(x)=\lim_{k\to\infty}\frac{-t_k^+}{\epsilon_k}\leq\lim_{k\to\infty}\frac{-t_k^-}{\epsilon_k}=v_-(z).$$
	Since $0\in\partial\{u_k>0\}\cap\partial\{u_k<0\}$ for every $k$, we also have $v_+(0)=v_-(0)=0$.
	
	In the case $l=\infty$, the same oscillation argument on $v_{\pm,k}$ yields the asserted graph convergence by applying the preceding partial boundary Harnack inequality in Lemma \ref{pbh2} with slopes $\alpha_k,\beta_k$. 
\end{proof}

As a direct consequence of Proposition \ref{prop2}, we have the following corollary. Here we follow the notation in \cite{DPSV21} and denote the jump set
$$\mathcal{A}_J=\{v_+<v_-\}\cap\{x\cdot\nu=0\}\cap B_{1/2}$$
and the contact set
$$\mathcal{A}_C=\{v_+=v_-\}\cap\{x\cdot\nu=0\}\cap B_{1/2}.$$

\begin{cor}
	Let $v_{\pm}$ be the limit functions in Proposition \ref{prop2}. Then the set $\{x\cdot\nu=0\}\cap B_{1/2}=\mathcal{A}_J\cup\mathcal{A}_C$. Moreover, if $x\in\mathcal{A}_J$, then $x$ has a uniform distance to the two-phase points of $u_k$. That is,
	$$\liminf_{k\to\infty}dist\left(x,\partial\{u_k>0\}\cap\partial\{u_k<0\}\right)>0.$$
	In particular, for all $x\in\mathcal{A}_J$, there exist sequences $x_k^\pm\in\partial\{u_k^\pm>0\}$ such that $x_k\to x$.
\end{cor}

\begin{proof}
	Exploit (2) in Proposition \ref{prop2}, for $x_k\in\partial\Omega_{u_k}^+\cap\partial\Omega_{u_k}^-$ converging to $x$, we have $v_{+,k}(x_k)=v_{-,k}(x_k)$ and thus $v_+(x)=v_-(x)$, which gives the conclusion.
\end{proof}

\subsection{Linearized problem} \label{s5-2}

This subsection shows that the limiting function $v_\pm$ solves the following linearized problems. The governing equation of $u_k^+$ is quite different from that in \cite{DPSV21}, which requires us to determine the explicit form of the equations and boundary conditions as $k\to\infty$.

The following technical lemma on touching sequence is instrumental in deriving the free boundary conditions for $v_\pm$. For notational simplicity we denote $a_\infty=H(\alpha_\infty^2)$ and $b_\infty=H(\alpha_\infty^2)+2\alpha_\infty^2H'(\alpha_\infty^2)$ for $\alpha:=\lim_{k\to\infty}\alpha_k$. Define the elliptic operator
\begin{equation} \label{e16}
\mathcal{L}_\infty:=a_\infty\Delta + (b_\infty-a_\infty)\partial_{\nu\nu}.
\end{equation}

\begin{lem} \label{lemA}
	Let $u_k, \epsilon_k, \alpha_k$ be as in the statement of Proposition \ref{prop2}, $v_k$ be defined as in \eqref{e11} and $v_\pm$ be as in Proposition \ref{prop2}. Then:
	\begin{enumerate}[label=(\roman*)]
		\item Let $P_+: \{x\cdot\nu>0\}\cap B_{1/2}\to\mathbb{R}$ be a function satisfying $\mathcal{L}_\infty P_+>0 (<0)$ and touching $v_+$ strictly from below(above) at $x_0\in B_{1/2}\cap\{x\cdot\nu=0\}$. Then there is a sequence of points $x_k\in\partial\Omega_{u_k}^+$ converging to $x_0$ and a sequence of comparison functions $Q_k$ touching $u_k^+$ from below(above) at $x_k$ such that
		$$\nabla Q_k^+(x_k)=\alpha_k\nu+\alpha_k\epsilon_k\nabla P_+(x_0)+o(\epsilon_k).$$
		
		\item Let $P_-:B_{1/2}\cap\{x\cdot\nu<0\}\to\mathbb{R}$ be a strictly subharmonic(superharmonic) function touching $v_-$ strictly from below(above) at $x_0\in B_{1/2}\cap\{x\cdot\nu=0\}$. Then there is a sequence of points $x_k\in\partial\Omega_{u_k}^-$ converging to $x_0$ and a sequence of comparison functions $Q_k$ touching $-u_k^-$ from below(above) at $x_k$ such that
		$$\nabla Q_k^-(x_k)=-\beta_k\nu-\beta_k\epsilon_k\nabla P_-(x_0)+o(\epsilon_k).$$
		
		\item Let $P=p(x\cdot\nu)^+-q(x\cdot\nu)^-+\bar{P}$ in $B_{1/2}$ for $p,q\in\mathbb{R}$, where
		\begin{equation*}
		\bar{P}=
		\begin{cases}
		\bar{P}_+, & x\cdot\nu\geq0, \\
		\bar{P}_-, & x\cdot\nu\leq0,
		\end{cases}
		\end{equation*}
		satisfies
		\begin{equation*}
		\begin{cases}
		\mathcal{L}_\infty\bar{P}_+>0 (<0), \\
		\Delta\bar{P}_->0 (<0),
		\end{cases}
		P_+=P_- \ \text{on} \ \{x\cdot\nu=0\}, \quad \partial_\nu\bar{P}=0.
		\end{equation*}
		Suppose that $P$ touches $v$ strictly from below(above) at $x\in\mathcal{C}$. Then there is a sequence of points $x_k\in\partial\Omega_{u_k}$ converging to $x_0$ and a sequence of comparison functions $Q_k$ touching $u_k$ from below(above) at $x_k$ such that
		\begin{align*}
		\nabla Q_k^+(x_k)&=\alpha_k\nu+\alpha_k\epsilon_k\nabla P_+(x_0)+o(\epsilon_k),\\
		\nabla Q_k^-(x_k)&=-\beta_k\nu-\beta_k\epsilon_k\nabla P_-(x_0)+o(\epsilon_k).
		\end{align*}
		In particular, if $p>0$ and $Q_k$ touches $u_k$ from below, then $x_k\notin\partial\{u_k<0\}\backslash\partial\{u_k>0\}$; if $q<0$ and $Q_k$ touches $u_k$ from above, then $x_k\notin\partial\{u_k>0\}\backslash\partial\{u_k<0\}$.
	\end{enumerate}
\end{lem}

The proof of Lemma \ref{lemA} is postponed to Appendix A for clarity and simplicity. Now we can establish the linearized problem.

\begin{prop} \label{prop3}
	Suppose $u_k$ is a sequence of minimizers of $\mathcal{J}$ in $B_1$ and $0\in\Gamma_{\rm tp}$. Let $\epsilon_k,\alpha_k$ be as in \eqref{e10}, $v_k$ be defined by \eqref{e11} and $l$ be as in \eqref{e12}. Let also $v_\pm$ be as in Proposition \ref{prop2}.
	\begin{enumerate}[label=(\roman*)]
		\item If $0\leq l<\infty$, then $v$ is a viscosity solution of the two membrane problem
		\begin{equation} \label{lim1}
		\begin{cases}
		\mathcal{L}_\infty v_+ = 0 & \text{in} \quad \{x\cdot\nu>0\}\cap B_{1/2}, \\
		\Delta v_-=0 & \text{in} \quad \{x\cdot\nu<0\}\cap B_{1/2}, \\
		\lambda_+^2 G'(\lambda_+^2)\partial_\nu v_+ + l\geq0, \ \lambda_-^2 \partial_\nu v_- + l\geq0 & \text{on} \quad \{x\cdot\nu=0\}\cap B_{1/2}, \\
		\lambda_+^2 G'(\lambda_+^2)\partial_\nu v_+ + l=0, \ \lambda_-^2 \partial_\nu v_- + l=0 & \text{on} \quad \mathcal{A}_J, \\
		\lambda_+^2 G'(\lambda_+^2)\partial_\nu v_+ = \lambda_-^2 \partial_\nu v_- & \text{on} \quad \mathcal{A}_C, \\
		v_+ \leq v_- & \text{on} \quad \{x\cdot\nu=0\}\cap B_{1/2},
		\end{cases}
		\end{equation}
		where $\mathcal{L}_\infty$ is defined in \eqref{e16}.
		\item If $l=\infty$, then $v$ is a viscosity solution of the transmission problem
		\begin{equation} \label{lim2}
		\begin{cases}
		\mathcal{L}_\infty v_+ = 0 & \text{in} \quad \{x\cdot\nu>0\}\cap B_{1/2}, \\
		\Delta v_-=0 & \text{in} \quad \{x\cdot\nu<0\}\cap B_{1/2}, \\
		\alpha_\infty^2 G'(\alpha_\infty^2)\partial_\nu v_+ = \beta_\infty^2 \partial_\nu v_- & \text{on} \quad \{x\cdot\nu=0\}\cap B_{1/2}, \\
		v_+ = v_- & \text{on} \quad \{x\cdot\nu=0\}\cap B_{1/2}.
		\end{cases}
		\end{equation}
	\end{enumerate}
\end{prop}

\begin{proof}
	We first prove for the case $0\leq l<\infty$.
	
	\emph{Step 1. Derive the governing equations for $v_\pm$.}
	
	Since $v_{-,k}$ is harmonic in $\{x\cdot\nu<0\}\cap B_{1/2}\subset\{v_->0\}\cap B_{1/2}$, by elliptic estimates the convergence of $v_{-,k}$ to $v$ is smooth and $v_-$ is harmonic in $\{x\cdot\nu<0\}\cap B_{1/2}$. It remains to prove the governing equation for $v_+$.
	
	Since weak and viscosity solutions coincide for uniformly elliptic equations in divergence form, we may take a comparison $C^2$-function $\varphi$ touches $v_+$ strictly from above, namely, $v_+(x)-\varphi(x)\leq v_+(x_0)-\varphi(x_0)=0$ for some $x_0\in\{x\cdot\nu>0\}\cap B_{1/2}$, and the equality holds if and only if $x=x_0$. Then for $B_r(x_0)\subset\{x\cdot\nu>0\}\cap B_{1/2}$, since $v_{+,k}\to v_+$ uniformly in $\overline{B_r(x_0)}$, there exists $x_k\to x_0$ such that $v_{+,k}-\varphi$ attains its maximum at $x_k$. Let $c_k:=v_{+,k}(x_k)-\varphi(x_k)$ and define
	$$\Phi_k(x):=\alpha_k(x\cdot\nu)+\alpha_k\epsilon_k(\varphi(x)+c_k).$$
	Then $\Phi_k(x_k)=u_k(x_k)$ and $u_k(x)-\Phi_k(x)=\alpha_k\epsilon_k(v_{+,k}(x)-\varphi(x)-c_k)\leq0$ near $x_k$, so $\Phi_k$ touches $u_k$ strictly form above. Thus $\Phi_k$ satisfies
	$$div\left( H(|\nabla\Phi_k|^2)\nabla\Phi_k \right)(x_k)\geq0.$$
	That is,
	\begin{align*}
	&\quad div\left( H(|\alpha_k\nu + \alpha_k\epsilon_k\nabla\varphi|^2)(\alpha_k\nu + \alpha_k\epsilon_k\nabla\varphi) \right)(x_k) \\
	&=H(|\alpha_k\nu + \alpha_k\epsilon_k\nabla\varphi(x_k)|^2)\Delta\varphi(x_k) \\
	&\quad + 2(\alpha_k\nu + \alpha_k\epsilon_k\nabla\varphi(x_k))H'(|\alpha_k\nu + \alpha_k\epsilon_k\nabla\varphi(x_k)|^2)D^2\varphi(x_k)(\alpha_k\nu + \alpha_k\epsilon_k\nabla\varphi(x_k)) \\
	&\geq0.
	\end{align*}
	The $C^2$ regularity of $\varphi$ allows us to pass the limit and we get
	$$\mathcal{L}_\infty\varphi(x_0)\geq0.$$
	Similarly, if $\varphi$ touches $v_+$ from below at $x_0$, then we can get
	$$\mathcal{L}_\infty\varphi(x_0)\leq0.$$
	This completes Step 1.
	
	\emph{Step 2. Derive the boundary conditions for $v_\pm$ on $\{x\cdot\nu=0\}\cap B_{1/2}$.}
	
	We focus on $v_+$ and suppose that $P_+=p(x\cdot\nu)+\bar{P}_+$ touches $v_+$ strictly from above at $x_0\in\{x\cdot\nu=0\}\cap B_{1/2}$, with
	$$\lambda_+^2G'(\lambda_+^2)p + l<0,$$
	where $\bar{P}_+$ satisfies $\mathcal{L}_\infty\bar{P}_+<0$ and $\partial_\nu\bar{P}_+=0$. Then there exist a sequence $x_k\to x_0$, $x_k\in\partial\{u_k>0\}$, and a series of comparison functions $Q_k$ touching $u_k^+$ from above at $x_k$, such that
	$$\nabla Q_k^+=\alpha_k\nu + \alpha_k\epsilon_k\nabla P_+(x_0) + o(\epsilon_k).$$
	Hence $\lambda_+^2\leq|\nabla Q_k^+(x_k)|^2=\alpha_k^2+2\alpha_k^2\epsilon_kp+o(\epsilon_k)$. Noticing that $l<\infty$, we have $G(\alpha_k^2)=G(\lambda_+^2)+O(\epsilon_k)$, which leads to
	\begin{align*}
	-l &= \lim_{k\to\infty}\frac{G(\lambda_+^2)-G(\alpha_k^2)}{2\epsilon_k} \\
	&\leq\lim_{k\to\infty}\frac{G(\alpha_k^2+2\alpha_k^2\epsilon_kp+o(\epsilon_k))-G(\alpha_k^2)}{2\epsilon_k} \\
	&=\lim_{k\to\infty}\frac{2G'(\alpha_k^2)\alpha_k^2\epsilon_kp+o(\epsilon_k)}{2\epsilon_k} \\
	&=\lambda_+^2G'(\lambda_+^2)p,
	\end{align*}
	which is a contradiction with $-l>\lambda_+^2G'(\lambda_+^2)p$. Thus
	$$\lambda_+^2 G'(\lambda_+^2)\partial_\nu v_+ + l\geq0 \quad \text{on} \quad \{x\cdot\nu=0\}\cap B_{1/2}.$$
	The argument for $v_-$ is symmetric.
	
	\emph{Step 3. Derive the boundary conditions for $v_\pm$ on $\mathcal{A}_J$.}
	
	Again we focus on $v_+$, and we only need to check
	$$\lambda_+^2 G'(\lambda_+^2)\partial_\nu v_+ + l\leq0 \quad \text{on} \quad \mathcal{A}_J.$$
	
	Suppose for contradiction that $P_+=p(x\cdot\nu)+\bar{P}_+$ touches $v_+$ strictly from below at $x_0\in\mathcal{A}_J$, and
	$$\lambda_+^2G'(\lambda_+^2)p + l>0,$$
	where $\bar{P}_+$ satisfies $\mathcal{L}_\infty\bar{P}_+>0$ and $\partial_\nu\bar{P}_+=0$. Then there exist a sequence $x_k\to x_0$, $x_k\in\partial\{u_k>0\}$, and a series of comparison functions $Q_k$ touching $u_k^+$ from below at $x_k$, such that
	$$\nabla Q_k^+=\alpha_k\nu + \alpha_k\epsilon_k\nabla P_+(x_0) + o(\epsilon_k).$$
	Hence $\lambda_+^2\geq|\nabla Q_k^+(x_k)|^2=\alpha_k^2+2\alpha_k^2\epsilon_kp+o(\epsilon_k)$. Since $l<\infty$, we have
	\begin{align*}
	-l &= \lim_{k\to\infty}\frac{G(\lambda_+^2)-G(\alpha_k^2)}{2\epsilon_k} \\
	&\geq\lim_{k\to\infty}\frac{G(\alpha_k^2+2\alpha_k^2\epsilon_kp+o(\epsilon_k))-G(\alpha_k^2)}{2\epsilon_k} \\
	&=\lim_{k\to\infty}\frac{2G'(\alpha_k^2)\alpha_k^2\epsilon_kp+o(\epsilon_k)}{2\epsilon_k} \\
	&=\lambda_+^2G'(\lambda_+^2)p,
	\end{align*}
	a contradiction with $-l<\lambda_+^2G'(\lambda_+^2)p$.
	
	\emph{Step 4. Derive the boundary condition for $v_\pm$ on $\mathcal{A}_C$.}
	
	We claim that $\lambda_+^2 G'(\lambda_+^2)\partial_\nu v_+ \leq \lambda_-^2 \partial_\nu v_-$ on $\mathcal{A}_C$; the opposite inequality follows symmetrically and completes the proof.
	
	Suppose by contradiction that $P=p(x\cdot\nu)^+ - q(x\cdot\nu)^- + \bar{P}$ touches $v$ strictly from below at $x_0\in\mathcal{A}_C$, with
	$$\lambda_+^2 G'(\lambda_+^2)p-\lambda_-^2 q>0,$$
	where $p,q\in\mathbb{R}$ and $\bar{P}$ satisfying condition (iii) in Lemma \ref{lemA}. Then there exist a sequence $x_k\to x_0$ on the free boundary of $u_k$, and a series of comparison functions $Q_k$ touching $u_k$ from below at $x_k$, such that
	$$\nabla Q_k^+=\alpha_k\nu + \alpha_k\epsilon_k\nabla P + o(\epsilon_k)$$
	and
	$$\nabla Q_k^-=-\beta_k\nu - \beta_k\epsilon_k\nabla P + o(\epsilon_k).$$
	In particular, $x_k\notin\partial\{u_k<0\}\backslash\partial\{u_k>0\}$. Otherwise $u_k\leq0$ in a neighborhood of $x_k$, contradicting to $Q_k\leq u_k$. We now distinguish two cases.
	
	(1) If $x_k\in\partial\{u_k>0\}\backslash\partial\{u_k<0\}$, then
	$$\lambda_+^2\geq|\nabla Q_k^+(x_k)|^2=\alpha_k^2+2\alpha_k^2\epsilon_kp+o(\epsilon_k),$$
	which indicates $-l\geq\lambda_+^2G'(\lambda_+^2)p$. However, since $P_-$ touches $v_-$ from below, we can deduce from Step 2 that $\lambda_-^2 q\geq-l$. This further implies that $\lambda_+^2G'(\lambda_+^2)p>-l$, a contradiction. 
	
	(2) If $x_k\in\partial\{u_k>0\}\cap\partial\{u_k<0\}$, then
	\begin{align*}
	G(\lambda_+^2)-\lambda_-^2 &\geq G(|\nabla Q_k^+(x_k)|^2) - |\nabla Q_k^-(x_k)|^2 \\
	&=G(\alpha_k^2)+2G'(\alpha_k^2)\alpha_k^2\epsilon_kp -\beta_k^2-2\beta_k^2\epsilon_kq+o(\epsilon_k) \\
	&=G(\alpha_k^2)-\beta_k^2+2\epsilon_k(G'(\alpha_k^2)\alpha_k^2p-\beta_k^2q) + o(\epsilon_k) \\
	&>G(\lambda_+^2)-\lambda_-^2,
	\end{align*}
	which is impossible.
	
	It remains to consider the case $l=\infty$. Suppose by contradiction that $\mathcal{A}_J\neq\varnothing$. The sliding argument in \cite{DPSV21}, Lemma 3.5, gives a function $P_+$ which touches $v_+$ strictly from below at $x_0\in\mathcal{A}_J$ with $\mathcal{L}_\infty P_+>0$. Applying Lemma \ref{lemA} (i), there exist a sequence $x_k\to x_0$, $x_k\in\partial\{u_k>0\}\backslash\partial\{u_k<0\}$, and a series of $Q_k$ touching $u_k^+$ from below that $|\nabla Q_k^+(x_k)|^2=\alpha_k^2+O(\epsilon_k)$. The one-phase free boundary condition yields
	$$G(\alpha_k^2)+O(\epsilon_k)=G(|\nabla Q_k^+(x_k)|^2)\leq G(\lambda_+^2),$$
	a contradiction with $l=\infty$. Hence $\mathcal{A}_J=\varnothing$ and $v_+=v_-$ on $\{x\cdot\nu=0\}\cap B_{1/2}$. Similarly as in Step 4, we have
	$$\alpha_\infty^2 G'(\alpha_\infty^2)\partial_\nu v_+ = \beta_\infty^2 \partial_\nu v_- \quad \text{on} \quad \{x\cdot\nu=0\}\cap B_{1/2}.$$
\end{proof}

\begin{rem}
	For the rescaled coefficients $H_c(s)=H(c^2s)$ mentioned in Remark \ref{rem2}, define
	$$a_\infty:=\lim_{k\to\infty}H_{c_k}(\alpha_k^2), \qquad b_\infty:=\lim_{k\to\infty} \left( H_{c_k}(\alpha_k^2) + 2\alpha_k^2H_{c_k}'(\alpha_k^2) \right)$$
	with $c_k\to\infty$ and set the operator
	$$\mathcal{L}_\infty v:=a_\infty\Delta v+ (b_\infty-a_\infty) \partial_{\nu\nu}v.$$
	Meanwhile, for $G_{c_k}(s)=c_k^{-2}G(c_k^2s)$, by the equicontinuity of $G_{c_k}'$ established in Remark \ref{rem2}, the Taylor expansion below holds uniformly in $c_k$ for $\alpha_k\geq L_0$. Hence
	$$G_{c_k}(|\nabla Q_k^+|^2)=G_{c_k}(\alpha_k^2)+2\alpha_k^2\epsilon_k G'_{c_k}(\alpha_k^2)p + o(\epsilon_k).$$
	Write $g_\infty:=\lim_{k\to\infty}G'_{c_k}(\alpha_k^2)$. The term $\alpha_\infty^2G'(\alpha_\infty^2)$ in the corresponding boundary conditions in Proposition \ref{prop3}, (ii) is replaced by $\alpha_\infty^2 g_\infty$.
\end{rem}

\subsection{Demonstration of the rule}

Let's recall the following regularity results for the limiting problems.

\begin{lem} \label{lem4}
	Let $B_r^\pm:=B_r\cap\{(x\cdot\nu)^\pm>0\}$. Suppose that $v_\pm\in C(\overline{B_{1/2}^\pm})$ with $\Vert v\Vert_{L^\infty(B_{1/2})}\leq1$ and $\Vert v\Vert_{L^\infty(B_{1/2})}\leq1$. Then the following statements hold.
	\begin{enumerate}
		\item 
		Suppose that $(v_+,v_-)$ is a viscosity solution of \eqref{lim1} with $0\leq l<\infty$, and $v_+(0)=v_-(0)$. Then there exist $C=C(\lambda_\pm, l)>0$ and $t, p, q\in\mathbb{R}$ satisfying $\lambda_+^2G'(\lambda_+^2)p=\lambda_-^2q\geq-l$ such that
		\begin{align*}
		&\sup_{B_r^+}|v_+(x)-v_+(0)-(t(x\cdot\nu^\perp)+p(x\cdot\nu)^+)| \\
		&+ \sup_{B_r^-} |v_-(x)-v_-(0)-(t(x\cdot\nu^\perp)-q(x\cdot\nu)^-)| \leq Cr^{3/2},
		\end{align*}
		where $\nu^\perp$ is a unit vector perpendicular to $\nu$ and $C=C(\lambda_\pm,l,a_\infty,b_\infty)$.
		
		\item 
		Suppose that $(v_+,v_-)$ is a viscosity solution of \eqref{lim2} with $l=\infty$, and $v_+=v_-$ on $B_{1/2}\cap\{x\cdot\nu=0\}$. Then there exist $C=C(\alpha_{\infty}, \beta_{\infty})>0$ and $t, p, q\in\mathbb{R}$ satisfying $\alpha_{\infty}^2G'(\alpha_\infty^2)p=\beta_{\infty}^2q$ such that
		\begin{align*}
		&\sup_{B_r^+}|v_+(x)-v_+(0)-(t(x\cdot\nu^\perp)+p(x\cdot\nu)^+)| \\
		&+ \sup_{B_r^-} |v_-(x)-v_-(0)-(t(x\cdot\nu^\perp)-q(x\cdot\nu)^-)| \leq Cr^2,
		\end{align*}
		where $C=C(\alpha_\infty,\beta_\infty,a_\infty,b_\infty)$.
	\end{enumerate}
\end{lem}

\begin{proof}
	Denote $m:=\sqrt{\frac{G'(\alpha_\infty^2)}{H(\alpha_\infty^2)}}$ and define the change of variables
	\begin{equation*}
	V(x):=
	\begin{cases}
	v_+(x\cdot\nu^\perp, mx\cdot\nu), & x\cdot\nu>0, \\
	v_-(x), & x\cdot\nu<0
	\end{cases}
	\end{equation*}
	in a suitably smaller ball, with the boundary conditions
	\begin{equation*}
	\begin{cases}
	\frac{\lambda_+^2G'(\lambda_+^2)}{m}\partial_\nu V_+ + l\geq0, \lambda_-^2 \partial_\nu v_- + l\geq0 & \text{on} \quad \{x\cdot\nu=0\}, \\
	\frac{\lambda_+^2G'(\lambda_+^2)}{m}\partial_\nu V_+ + l=0, \ \lambda_-^2 \partial_\nu v_- + l=0 & \text{on} \quad \mathcal{A}_J, \\
	\frac{\lambda_+^2G'(\lambda_+^2)}{m}\partial_\nu V_+ = \lambda_-^2 \partial_\nu v_- & \text{on} \quad \mathcal{A}_C
	\end{cases}
	\end{equation*}
	for the two-membrane problem, and
	$$\frac{\alpha_\infty^2G'(\alpha_\infty^2)}{m}\partial_\nu V_+ = \beta_\infty^2 \partial_\nu v_- \quad \text{on} \quad \{x\cdot\nu=0\}$$
	for the transmission problem.
	Then the limiting problems \eqref{lim1} and \eqref{lim2} are reduced to the system in \cite{DPSV21}, Lemma 3.12 and Lemma 3.11 respectively.
\end{proof}

Now we are ready to prove the rule of ``flatness implies $C^{1,\gamma}$", Theorem \ref{rule}.

\begin{proof}[Proof of Theorem \ref{rule}]
	We give the proof of Lemma \ref{lem1} and Lemma \ref{lem2}, which completes the proof of Theorem \ref{rule}.
	
	To prove Lemma \ref{lem1}, consider a sequence of minimizers $u_k$ and coefficients $\max\{\lambda_+,L_0\}\leq\alpha_k\leq L_1$ such that
	$$\epsilon_k=\Vert u_k - H_{\alpha_k,\nu} \Vert_{L^\infty(B_1)}\to0,$$
	and $G(\alpha_k^2)-\beta_k^2=G(\lambda_+^2)-\lambda_-^2$. Let $v_{\pm,k}$ be the sequence of functions defined as in \eqref{e11}. Then $v_{\pm,k}\to v_\pm\in C(\overline{B_{1/2}^\pm})$ as in Proposition \ref{prop2}, where $B_{1/2}^\pm=B_{1/2}\cap\{(x\cdot\nu)^\pm>0\}$.
	
	Suppose first that $0\leq\alpha_k-\lambda_+\leq M\epsilon_k$ for a fixed $M>0$. Passing to a further subsequence we may assume that $l=\lim_{k\to\infty}\frac{G(\alpha_k^2)-G(\lambda_+^2)}{2\epsilon_k}<\infty$ and $\alpha_k\to\lambda_+$, $\beta_k\to\lambda_-$. Moreover, Proposition \ref{prop3} shows that $(v_+,v_-)$ solves the two-membrane problem \eqref{lim1}. By Lemma \ref{lem4}, there exist $t,p, q\in\mathbb{R}$ satisfying $\lambda_+^2G'(\lambda_+^2)p=\lambda_-^2q\geq-l$, such that for all $r\in(0,1/4)$,
	$$\sup_{B_r^+}|v_+(x)-t(x\cdot\nu^\perp)-p(x\cdot\nu)| + \sup_{B_r^-}|v_-(x)-t(x\cdot\nu^\perp)-q(x\cdot\nu)|\leq Cr^{3/2}.$$
	
	Analogously, to prove Lemma \ref{lem2} we argue by contradiction and take a sequence of $\alpha_k,\epsilon_k, M_k$ such that $\frac{\alpha_k-\lambda_+}{\epsilon_k}\geq M_k\to\infty$. Since $\alpha_k\geq L_0$ and $G'\geq H_m$, it follows that $l=\infty$. Proposition \ref{prop3} and Lemma \ref{lem4} indicate
	$$\sup_{B_r^+}|v_+(x)-t(x\cdot\nu^\perp)-p(x\cdot\nu)| + \sup_{B_r^-}|v_-(x)-t(x\cdot\nu^\perp)-q(x\cdot\nu)|\leq Cr^2$$
	for $t,p,q\in\mathbb{R}$ satisfying $\alpha_\infty^2G'(\alpha_\infty^2)p=\beta_\infty^2 q$.
	
	Now set $\tilde{\alpha}_k:=\alpha_k(1+\epsilon_kp)+\delta_k\epsilon_k$ and $\nu_k:=\frac{\nu+\epsilon_kt\nu^\perp}{\sqrt{1+\epsilon_k^2t^2}}$, where $\delta_k\to0$ is chosen such that $\tilde{\alpha}_k\geq\lambda_+$. Note that such a sequence exists naturally when $l=\infty$; as for the case $l<\infty$, since $\lambda_+^2G'(\lambda_+^2)p\geq-l$, we have
	$$\alpha_k(1+\epsilon_kp)=\left( \lambda_+ + \frac{l}{\lambda_+G'(\lambda_+^2)}\epsilon_k + o(\epsilon_k) \right)(1+\epsilon_kp)\geq\lambda_+ + o(\epsilon_k),$$
	which ensures that $\tilde{\alpha}_k\geq\lambda_+$. Direct calculation shows
	$$|\tilde{\alpha}_k-\alpha_k|+|\nu_k-\nu|\leq C_1\epsilon_k$$
	for a constant $C_1$ independent of $k$. Furthermore, it holds that
	$$\tilde{\alpha}_k x \cdot\nu_k=\alpha_k x\cdot\nu + \alpha_k\epsilon_k\left( t(x\cdot\nu^\perp)+p(x\cdot\nu) \right)+o(\epsilon_k)$$
	and
	$$\tilde{\beta}_k x \cdot\nu_k=\beta_k x\cdot\nu + \beta_k\epsilon_k\left( t(x\cdot\nu^\perp)+q(x\cdot\nu) \right)+o(\epsilon_k)$$
	uniformly on $B_{4r}$ for any sufficiently small $r>0$. Combining with the relationship
	\begin{equation*}
	\begin{cases}
	\sup_{\overline{\{u_k>0\}}\cap B_{4r}} |v_{+,k}(x)-t(x\cdot\nu^\perp)-p(x\cdot\nu)|\leq Cr^{1+\theta}+o(1), \\
	\sup_{\overline{\{u_k<0\}}\cap B_{4r}} |v_{-,k}(x)-t(x\cdot\nu^\perp)-q(x\cdot\nu)|\leq Cr^{1+\theta}+o(1)
	\end{cases}
	\end{equation*}
	for $\theta=\frac12$ when $l<\infty$ and $\theta=1$ when $l=\infty$, we get
	\begin{equation*}
	\begin{cases}
	|u_k-\tilde{\alpha}_k(x\cdot\nu_k)|\leq C\epsilon_k r^{1+\theta} + o(\epsilon_k) & \text{in} \quad \{u_k>0\}\cap B_{2r}, \\
	|u_k-\tilde{\beta}_k(x\cdot\nu_k)|\leq C\epsilon_k r^{1+\theta} + o(\epsilon_k) & \text{in} \quad \{u_k<0\}\cap B_{2r}.
	\end{cases}
	\end{equation*}
	Since $\tilde{\beta}_k / \tilde{\alpha}_k$ is uniformly bounded, w obtain
	$$|u_k - H_{\tilde{\alpha}_k,\nu_k}|\leq C\epsilon_k r^{1+\theta} + o(\epsilon_k) \quad \text{in} \quad \{u_k\neq0\}\cap B_{2r}.$$
	Notice that this estimate also covers points where $u_k$ and $H_{\tilde{\alpha}_k,\nu_k}$ have different signs. The same estimate holds in $B_r\cap\{u_k=0\}$ for sufficiently large $k$ by the monotonicity of $H_{\tilde{\alpha}_k,\nu_k}$ in $\nu$, since the initial flatness places $B_r\cap\{u_k=0\}$ between two free boundary points in $B_{2r}$ along $\nu$. Consequently,
	$$|u_k - H_{\tilde{\alpha}_k,\nu_k}|\leq C\epsilon_k r^{1+\theta} + o(\epsilon_k) \quad \text{in} \quad B_r.$$
	Now for any fixed $0<\eta<\frac12$, choose $\sigma$ and $r=\rho$ satisfying $\eta<\sigma<\frac12$ and $C\rho^{\theta-\sigma}<\frac12$. In the case of Lemma \ref{lem2}, \eqref{cond2} and slope bounds $[L_0,L_1]$ ensure the parameter $C$ to be uniform, so the choice of $\rho$ is independent of the contradiction sequence. Then for sufficiently large $k$, by the one-homogeneity of $H_{\tilde{\alpha}_k,\nu_k}$, we have
	$$\Vert u_{\rho,k}-H_{\tilde{\alpha}_k,\nu_k} \Vert_{L^\infty(B_1)} \leq \rho^\sigma\epsilon_k$$
	with $u_{\rho,k}=\frac{u_k(\rho x)}{\rho}$. Thus, for all sufficiently large $k$, the pair $(\tilde{\alpha}_k,\nu_k)$ satisfies both \eqref{e08} and \eqref{e09} at the chosen scale, contradicting the choice of the sequence. This establishes the assertion in Lemma \ref{lem1} and Lemma \ref{lem2}.
\end{proof}

\appendix

\section{Proof of a technical lemma for the linearized problem}

This section exhibits the proof of Lemma \ref{lemA} here, which is obtained analogously by adapting the argument in \cite{DPSV21}, Lemma 3.10.

\begin{proof}[Proof of Lemma \ref{lemA}]
	We divide the proof into three steps.
	
	\emph{Step 1. Construction of $Q$ with the desired gradient.}
	
	Denote for simplicity $B_{1/2}^\pm:=\{(x\cdot\nu)^\pm>0\}\cap B_{1/2}$. Define $\bm{T}_\epsilon: B_{1/2}^+\to\mathbb{R}^2$ by
	$$\bm{T}_\epsilon(x)=x-\epsilon P\nu=(x_1-\epsilon\nu_1 P,x_2-\epsilon\nu_2 P)$$
	for $x=(x_1,x_2)\in B_{1/2}^+$ and $\nu=(\nu_1,\nu_2)$. Then $\bm{T}_\epsilon$ is a bijection in $B_{1/2}^+$ for $\epsilon\ll\Vert P \Vert_{C^1}^{-1}$, and $U_\epsilon:=\bm{T}_\epsilon(B_{1/2}^+)\subset B_1$. Without loss of generality, assume $\nu_2>0$. Take $\bm{Q}_\epsilon=\bm{T}_\epsilon^{-1}$ and $Q_\epsilon=\alpha(\bm{Q}_\epsilon\cdot\nu)$ for $\alpha\in\mathbb{R}$, then it holds
	$$Q_\epsilon(x-\epsilon P\nu)=\alpha(x\cdot\nu):U_\epsilon\to\left( 0,\frac12 \right).$$
	Extend $Q_\epsilon$ by $0$ in $B_{1/2}\backslash\{Q_\epsilon>0\}$; direct calculation shows
	$$\nabla Q_\epsilon=\alpha\nu+\alpha\epsilon\nabla P+o(\epsilon).$$
	
	\emph{Step 2. Construction of touching points.}
	
	We prove (i) for a test function $P_+$ touching $v_+$ strictly from below at $x_0$.
	
	Let $Q_{k,t}$ be the function introduced in Step 1 with $\epsilon=\epsilon_k$, $\alpha=\alpha_k$ and $P=P_+ + t$. By Proposition \ref{prop2} and the sliding argument of \cite{DPSV21}, Appendix A, there exists $t_k\to0$ and $x_k\to x_0$, up to a subsequence, such that $Q_{k,t_k}$ touches $u_k^+$ from below at $x_k$.
	
	Recall that $\mathcal{L}_\infty P_+>0$, we obtain
	\begin{align*}
	div\left( H(|\nabla Q_{k,t_k}|^2)\nabla Q_{k,t_k} \right) &=\alpha_k\epsilon_k \left( H(\alpha_k^2)\Delta P_+ + 2\alpha_k^2H'(\alpha_k^2)\partial_{\nu\nu}P_+ \right) + o(\epsilon_k) \\
	&>0
	\end{align*}
	for sufficiently large $k$. The comparison principle yields that $x_k\in\partial\{u_k>0\}$. Moreover,
	$$\nabla Q_{k,t_k}=\alpha\nu+\alpha_k\epsilon_k\nabla P_+(x_0)+o(\epsilon_k).$$
	Thanks to the convergence $x_k\to x_0\in \{x\cdot\nu=0\}\cap B_{1/2}$ as $k\to\infty$, we clearly obtain the desired conclusion. The proof of (ii) is same, with the Laplacian in the negative phase and the signed function $-u_k^-$.
	
	\emph{Step 3. Proof for item (iii).}
	
	Denote
	\begin{equation*}
	P=
	\begin{cases}
	P_+=p(x\cdot\nu)+\bar{P}_+ & \text{in} \quad B_{1/2}^+, \\
	P_-=q(x\cdot\nu)+\bar{P}_- & \text{in} \quad B_{1/2}^-.
	\end{cases}
	\end{equation*}
	Let $\bm{T}^\pm$ be the corresponding transformations from Step 1. Since $P_+=P_-$ on $\{x\cdot\nu=0\}$, $P_\pm+t$ define a two-phase comparison function $Q_{k,t}$ with a common interface. Since $Q_{k,t_k}$ is strictly increasing in $\nu$-direction, it cannot touch $u_k$ from below in the interior of $\{u_k=0\}$. Applying the sliding argument in Step 2, it gives $t_k\to0$ and $x_k\to x_0$ such that $Q_{k,t_k}$ touches $u_k$ from below at $x_k\in\partial\{u_k>0\}$. The strict inequalities $\mathcal{L}_\infty P_+>0$ and $\Delta P_->0$ exclude the interior contact in either phase. Hence $x_k$ lies on the free boundary of $u_k$, and
	\begin{align*}
	\nabla Q_k^+(x_k)&=\alpha_k\nu+\alpha_k\epsilon_k\nabla P_+(x_0)+o(\epsilon_k),\\
	\nabla Q_k^-(x_k)&=-\beta_k\nu-\beta_k\epsilon_k\nabla P_-(x_0)+o(\epsilon_k).
	\end{align*}
	Moreover, $x_k\notin\partial\{u_k<0\}\backslash\partial\{u_k>0\}$, otherwise $u_k\leq0$ near $x_k$, whereas $Q_{k,t_k}$ takes positive values near $x_0$, contradicting $Q_{k,t_k}\leq u_k$. For contact above the same argument applies. This proves (iii).
\end{proof}

\subsubsection*{Acknowledgment}
\subsubsection*{Declaration of competing interest} The author declares there is no conflicts of interests. 
\subsubsection*{Data availability} No data was used for the research described in the article.

\bibliographystyle{plain}
\bibliography{ref}

\end{document}